\documentclass[12pt]{amsart}
\usepackage{macros}
\usepackage{enumitem}

\usepackage{hyperref}

\usepackage{url}

\newtheorem*{ack}{Acknowledgements}
\newtheorem*{AIack}{AI Statement}
\newtheorem*{theorem*}{Theorem}

\usepackage{mathtools}
\usepackage{cleveref}

\author{Francisco Gallardo}
\email{fsg22700@uga.edu} 
\address{Department of Mathematics, University of Georgia, Athens, GA 30602, USA}

\author{Felipe Hernandez}
\email{fih85379@uga.edu} 
\address{Department of Mathematics, University of Georgia, Athens, GA 30602, USA}

\author{Siddharth Mathur}
\email{siddharth.mathur@uga.edu}
\address{Department of Mathematics, University of Georgia, Athens, GA 30602, USA}

\begin{document}

\title
[Azumaya algebras on Abelian torsors]
 {Azumaya algebras on Abelian torsors}
\date{December 22, 2026}
\vspace{-.8cm}

\begin{abstract} In this article we study Grothendieck's question on the surjectivity of the Brauer map $\mathrm{Br}(X) \hookrightarrow \mathrm{Br}'(X)=H^2(X,\mathbb{G}_m)_{\mathrm{tors}}$ when $X/S$ is a family of abelian varieties over a base scheme $S$. Note that $X$ can be non-quasi-projective, even non-schematic, already when $S$ is the spectrum of a local ring. We proceed by showing classes in $H^2(X,\mu_n)$ can be killed after a finite locally free cover $X' \to X$ when $S$ admits an ample line bundle. In the case when $X/S$ is an abelian scheme, we determine the action of $[n]^*$ on $H^2(X,\mathbb{G}_m)$. This is achieved by proving a theorem of the cube for the functor $H^2(-,\mu_n)$ when $n$ is not necessarily invertible, extending a result of Hoobler. The general case is treated by establishing the resolution property for any gerbe over a quasi-projective base $S$ which is banded by a finite locally free commutative $S$-group scheme. Some key ingredients are slicing techniques to neutralize gerbes, the representability of the second higher cohomology sheaf of $\mu_p$ when $p$ is nilpotent on $S$, and Elkik approximation. 

\noindent 
\end{abstract} 
\maketitle

\vspace{-.8cm}

\section{Introduction}

A smooth proper morphism of algebraic spaces $X/S$ is a \emph{family of abelian varieties} if its geometric fibers admit the structure of an abelian variety. If such a family $X/S$ also admits a section then we call it an \emph{abelian scheme}. Although it is a classical fact that abelian varieties are projective, Raynaud constructed families of abelian varieties which need not admit an ample line bundle, even when $S$ is the spectrum of a local ring (see \cite{zbMATH03310648}). This makes such objects a natural testing ground for the following well-known question for a given quasi-compact scheme $X$:

\begin{Question} \label{q:grothendieck} (Grothendieck) Is every class in the cohomological Brauer group $\mathrm{Br}'(X) \coloneqq H^2(X,\mathbb{G}_m)_{\mathrm{tors}}$ representable by an Azumaya algebra? 
\end{Question}

Indeed, the strongest result is that of Gabber: if $X$ admits an ample line bundle then every torsion class has an Azumaya representative (see \cite{gabber1981some} and \cite[Thm. 4.2.1]{MR4304038}). Although there are known counterexamples to Grothendieck's question, all of them are highly non-separated. As such, it remains a longstanding challenge to either produce a separated counterexample or prove that none exist. As such, Raynaud’s work shows that families of abelian varieties provide a fertile source of examples. Our first result concerns the case when $X$ is an abelian scheme: if an element in $\mathrm{Br}'(X)$ is trivial along the identity section then it is representable by an Azumaya algebra. This shows that one will not find interesting counterexamples to Question \ref{q:grothendieck} for an abelian scheme $A/S$, indeed if it fails on $A$ it is because it fails already on $S$. 

\begin{Theorem} (see \ref{cor:pkills}) \label{Thm:main} Fix a quasi-compact scheme $S$. If $A/S$ is an abelian scheme with identity section $e$, then every class in 
\begin{equation}
H^2_N(A,\mathbb{G}_m)_{\mathrm{tors}}\coloneqq\mathrm{Ker}[e^*\colon H^2(A,\mathbb{G}_m)_{\mathrm{tors}} \to H^2(S,\mathbb{G}_m)]
\label{eq:splitting}
\end{equation}
is representable by an Azumaya algebra. 
\end{Theorem}

When $S$ is also assumed to be reduced and geometrically unibranch, Hoobler has proven a version of Theorem \ref{Thm:main} for torsion classes with order prime to the residue characteristics of $S$ (see \cite[Cor. 2.6 and Thm. 3.3]{MR311664}) \footnote{Note that these regularity conditions on $S$ force the existence of a relatively ample line bundle of $A$, see Example \ref{ex:nonprojabsch}. In fact, Azumaya algebras can be readily produced in this setting for many pointed schemes beyond the abelian case (see Section \ref{sec:3}). However, in Remark \ref{rem:hoobleralready}, we explain why Hoobler's arguments in \cite{MR311664} do not really require these regularity hypotheses.}. This is achieved by proving a theorem of the cube for the $\ell$-primary torsion in $H^2(A,\mathbb{G}_m)$, when $\ell \in \mathcal{O}_S^{\times}$ (see \cite[Prop. 2.5 (2)]{MR311664}) and relies on fundamental base change results from \'etale cohomology. When $n$ is not invertible on $S$, these methods fail. To surmount this difficulty we adapt Jannsen's continuous \'etale cohomology (see \cite{Jannsen}) to study the flat cohomology of an abelian scheme. When this is combined with the recent work of Bragg-Olsson \cite{bragg2025representabilitycohomologyfiniteflat} and Madapusi-Mondal \cite{madapusi2025perfectfgaugesfiniteflat} we can use approximation results to obviate the need for base change theorems in flat cohomology. In this way we obtain a theorem of the cube without restrictions.

\begin{Theorem} (see \ref{cor:alln} and \ref{prop:pcube}) \label{thm:alln} Fix a scheme $S$, suppose $n \geq 2$ is an integer and let $\mathrm{AbSch}/S$ denote the category of abelian schemes over $S$. If the functor $F\colon (\mathrm{AbSch}/S)^{\mathrm{op}} \to \mathrm{Ab}$ denotes either $H^2(-,\mu_{n})$ or $H^2(-,\mathbb{G}_m)$, then $F$ is quadratic. That is, for any triple of abelian $S$-schemes $A,B,C$ and the natural three inclusions $a,b,c$ of pairwise products into the triple product coming from the three identity sections, the map $(F(a),F(b),F(c))$ below is injective:
\[F(A \times_S B \times_S C) \to F(A \times_S B) \oplus F(A \times_S C) \oplus F(B \times_S C)\] 
\end{Theorem}

\noindent This allows us to determine the action of the multiplication-by-$n$ maps $[n]\colon A \to A$ on $H^2(A,\mathbb{G}_m)$ and thereby produce the desired Azumaya representatives.

The reader will have noticed that an arbitrary family $X/S$ of abelian varieties need not admit a section. However, all such $X/S$ are automatically torsors under the abelian scheme $A=(\mathrm{Pic}^0_{X/S})^{\vee}$. In the absence of a section, the cohomological Brauer group of $S$ need not admit a canonical complementary summand in $H^2(X,\mathbb{G}_m)_{\mathrm{tors}}$ as in (\ref{eq:splitting}). For this reason, we focus on the case when $S$ admits an ample line bundle and study all the cohomological Brauer classes on $X$ simultaneously. Note that even with this assumption, in fact even when $S$ is affine, Raynaud has constructed examples of torsors under abelian schemes over $S$ which are non-schematic algebraic spaces. Also, without a section, one loses access to the multiplication-by-$n$ maps $[n]$. Indeed, although each geometric fiber admits such a map, in general there is an obstruction to finding a compatible collection of such maps over $S$.

Given a torsor $X/S$ under an abelian scheme $A/S$, the existence of maps which behave like the multiplication-by-$n$ maps is equivalent to the $n$-divisibility of the associated class $[X/S] \in H^1(S,A)$. We explain the key reduction to the divisible case. The obstruction to divisibility of $[X/S]$ is represented by a gerbe $\mathcal{X}$ over $S$ banded by the finite flat commutative group scheme $A[n]/S$. Indeed, the Kummer sequence associated to $[n]\colon A \to A$ yields 
\[
H^1(S,A)\xrightarrow{[n]} H^1(S,A)\xrightarrow{\delta} H^2(S,A[n]).
\]
Now, when $\mathcal{X}$ is a global quotient stack, that is, when it can be written as $[Z/\mathrm{GL}_n]$ for some algebraic space $Z$, then one may employ a slicing argument of Kresch-Vistoli (see \cite{KreschVistoli} and \cite{oneres}) to show that $n$-divisibility holds after a finite locally free cover of $S$. In this way, we give a sufficient criterion for the existence of Azumaya algebras in terms of gerbes banded by the finite locally free commutative group schemes $A[n]$. 

\begin{proposition} (see \ref{lem:divisibleafterflat}) \label{prop:sufficientbrbr'} Fix a scheme $S$ with an ample line bundle and suppose that $X/S$ is a smooth proper morphism whose geometric fibers are abelian varieties. For any $n \in \mathbb{N}$, every class in $H^2(X,\mathbb{G}_m)[n]$ is representable by an Azumaya algebra if every $(\mathrm{Pic}^0_{X/S})^{\vee}[2n]$-gerbe on $S$ is a global quotient stack. \end{proposition}

This is well understood when $G$ is instead finite \'etale over $S$, due to results of Gabber (see \cite{gabber1981some} and \cite[Thm. 4.2.1]{MR4304038}), Bragg-Hall-Mathur (see \cite[Thm. 6.3]{bragg2025unipotentmorphisms}), and Olander-Olsson (see \cite[Cor. 4.8]{olander2025gerbestrigonalizablegroupschemes}). However,  the finite locally free group schemes $A[n]/S$ can be quite complicated. For example, Raynaud has shown that any finite locally free commutative group $S$-scheme embeds into an abelian scheme Zariski-locally on $S$. In this article we extend the results above and give a proof that any gerbe banded by a finite locally free commutative group scheme over a quasi-projective base is a global quotient stack. 

\begin{Theorem} (see \ref{thm:finiteflatquotientstacks} and \ref{lem:quotientstacks}) \label{Thm:main4} Fix a scheme $S$ with an ample line bundle. \begin{enumerate} 

\item Let $G/S$ denote a finite locally free commutative group scheme and suppose $\mathcal{X}/S$ is a gerbe banded by $G$. Then $\mathcal{X}$ is a global quotient stack and satisfies the resolution property. 

\item Let $X/S$ be a smooth proper morphism of algebraic spaces whose geometric fibers are abelian varieties. Then every class $\alpha \in H^2(X,\mathbb{G}_m)_{\mathrm{tors}}$ is representable by an Azumaya algebra i.e. $\mathrm{Br}(X)=\mathrm{Br}'(X)$.
\end{enumerate} \end{Theorem}

\begin{ack} We would like to thank K\k{e}stutis \v{C}esnavi\v{c}ius, Neeraj Deshmukh, Aise Johan de Jong, Jack Hall, Ariyan Javanpeykar, Andrew Kresch, and Noah Olander for helpful comments and discussions. The third author was supported by the European Research Council (ERC) under the European Union’s Horizon 2020 research and innovation programme (grant agreement No. 851146) and the University of Georgia's startup grant. The third author would also like to express his appreciation to the Institut Mittag-Leffler and the Institut des Hautes Études Scientifiques for their hospitality and excellent working conditions - this research was partially conducted at these institutes. All three authors were supported by ANID (Agencia Nacional de Investigación y Desarrollo, Chile) through FONDECYT Regular Grant No.~1230402. This work builds on the Master's thesis of the first two authors. \end{ack}

\begin{AIack} We attribute the proof of Theorem \ref{thm:finiteflatquotientstacks} to ChatGPT Sol. The third author had tried to prove the result by constructing the same vector bundle $W$ but wrongly believed it was not faithful since $g^*V$ is not faithful (see the proof of \ref{thm:finiteflatquotientstacks}). In conversation with ChatGPT Sol, the third author learned of Example \ref{ex:dualunivtrick} below i.e. that although the universal character is not faithful, its push-forward $f_*L$ is. This implies $W$ is faithful despite the fact that $g^*V$ isn't, thereby giving a simple proof of Theorem \ref{thm:finiteflatquotientstacks}. Our previous iterations of this theorem were weaker, and their proofs were more complicated. \end{AIack}

\section{Brauer groups and Quotient stacks}

It is well-known that the Brauer group of a field $k$ can be interpreted using central simple algebras or as $H^2(\mathrm{Gal}(k),(k^{\mathrm{sep}})^{\times})$. In \cite{Brauer2}, Grothendieck generalizes both of these to schemes and we give a brief summary of his constructions here. Recall that on any locally ringed site, there is an exact sequence of sheaves of groups for any integer $n \geq 1$
\begin{equation}
\label{eqn.noetherskolem}
1\to  \mathbb{G}_m \to \mathrm{GL}_n \to \mathrm{PGL}_{n} \to 1
\end{equation}

\begin{definition} \label{def:brbr'} Fix a quasi-compact algebraic stack $X$, the \emph{cohomological Brauer group} of $X$ is $\mathrm{Br}'(X)=H^2(X,\mathbb{G}_m)_{\mathrm{tors}}$. The \emph{geometric Brauer group} consists of those $x \in \mathrm{Br}'(X)$ which are in the image of $\delta_n\colon  H^1(X,\mathrm{PGL}_n) \to H^2(X,\mathbb{G}_m)$ (where $\delta_n$ is induced by (\ref{eqn.noetherskolem})) for some positive integer $n$. \end{definition}

\begin{remark} \label{rem:bragroup?} The group structure of $\mathrm{Br}(X)$ can be described in terms of Azumaya algebras (these are locally free $\mathcal{O}_X$-algebras which are \'etale locally isomorphic to $\mathrm{End}_{\mathcal{O}_X}(\mathcal{O}_X^{\oplus n})$, see \cite[Sec. V.4]{giraud}). Indeed, $\mathrm{Br}(X)$ is in bijective correspondence with the set of Azumaya algebras under the following equivalence relation: $\mathcal{A} \sim \mathcal{A}'$ if there are vector bundles $V$ and $V'$ of positive rank everywhere on $X$ and an isomorphism of $\mathcal{O}_X$-algebras $\mathcal{A} \otimes \underline{\mathrm{End}}(V) \cong \mathcal{A}' \otimes \underline{\mathrm{End}}(V')$. Then, under this correspondence $[\mathcal{A}]\cdot_{\mathrm{Br}(X)}[\mathcal{A'}]=[\mathcal{A} \otimes \mathcal{A'}]$. \end{remark}

\noindent We may now rephrase Question \ref{q:grothendieck} (see \cite[Sec. 2]{Brauer2}): 

\begin{Question} \label{q:brbr'} Given a quasi-compact scheme $X$, is the inclusion $\mathrm{Br}(X) \subset \mathrm{Br}'(X)$ an equality? \end{Question}

\begin{remark} \label{rem:brbr'lit} There has been significant progress on Question \ref{q:brbr'}. Perhaps the best known result is due to Gabber: the two Brauer groups coincide over a scheme $X$ which admits an ample line bundle (see \cite[1.1]{dejongample} or \cite[Thm. 4.2.1]{MR4304038}). On the other hand, there are non-separated singular surfaces $X$ for which $\mathrm{Br}(X) \neq \mathrm{Br}'(X)$ (see \cite[Cor. 3.11]{EHKV}). However, not much is known when $X$ is a (non-quasiprojective) variety. One result is the following: if $X$ is the contraction of a finite collection of curves in a quasiprojective variety, then $\mathrm{Br}(X) = \mathrm{Br}'(X)$ (see \cite[Thm. 3]{mathur2020experiments} and \cite[Thm. 3.1]{enoughAzumaya}). This settles, in the affirmative, the case of two dimensional varieties. However, higher dimensional varieties still seem to be out of reach. We note that there has also been recent work on the problem when $X$ is an algebraic stack (see \cite{SidRes}, \cite{Sidthesis}, and \cite{MR4703553}). 
\end{remark}

A useful tool was given by Gabber, it implies that it is enough to show a class in $\mathrm{Br}'(X)$ is represented by an Azumaya algebra after a finite locally free cover $X' \to X$. 

\begin{lemma} (\cite[Lem. II.4]{gabber1981some}) Let $S$ be a quasi-compact algebraic stack and $y \in \mathrm{Br}'(S)$. If there is a finite locally free surjective morphism $T \to S$ such that $y|_{T} \in \mathrm{Br}(T)$, then $y \in \mathrm{Br}(S)$. \end{lemma}

In the groundbreaking \cite{EHKV}, a connection is drawn between Grothendieck's question and the global structure of algebraic stacks. Note that this link depends on the correspondence between cohomology classes $\alpha \in H^2(S,G)$ and banded $G$-gerbes $X/S$ for a sheaf of abelian groups $G$ (see \cite[12.2.2]{MR3495343}).

\begin{definition} \label{def:quot} An algebraic stack $X$ is said to be a \emph{global quotient stack} (or sometimes a \emph{quotient stack}) if there is a quasi-compact and quasi-separated algebraic space $Z$ and an isomorphism $X=[Z/\mathrm{GL}_n]$ for some non-negative integer $n$. \end{definition}

\noindent Now we can state the criterion from \cite{EHKV}. The cited reference establishes the result for a Noetherian base scheme $S$, but a standard approximation argument shows the following.

\begin{Theorem} \label{thm:EHKVquotient} (\cite[Thm. 3.6]{EHKV}) Fix a qcqs scheme $S$ and let $X/S$ be the $\mathbb{G}_m$-gerbe corresponding to $\alpha \in H^2(S,\mathbb{G}_m)$. Then $\alpha$ belongs to the geometric Brauer group if and only if $X$ is a global quotient stack. Moreover, if $n\alpha=0$ for an integer $n \geq 1$ and $\beta \in H^2(S,\mu_n)$ maps to $\alpha$ via the Kummer sequence, then $\alpha \in \mathrm{Br}(S)$ if and only if the $\mu_n$-gerbe representing $\beta$ is a global quotient stack. \end{Theorem}

In general it is quite difficult to show that a given algebraic stack is a global quotient. This has been an active area of research for 25 years, and relates to other fundamental themes in algebraic geometry, for example, the resolution property (see \cite[Thm. 1.1]{TotaroRes}, \cite[Thm. 1.1, Thm. 6.10]{GrossRes}, and \cite[Thm. 2.15]{bragg2025unipotentmorphisms}) and the construction of vector bundles (see \cite{MR4589368}). 

\begin{Example} \label{ex:quotientstacks} There are some geometric conditions which guarantee a global quotient structure. For instance, if $S$ is a normal Noetherian scheme and $X$ is an $S$-smooth separated Deligne-Mumford stack with a coarse moduli space having an ample line bundle then $X$ is a global quotient stack and has the resolution property (see, \cite[Thm. 2]{KreschVistoli}, \cite[Thm. B]{bragg2025unipotentmorphisms}, and \cite[Thm. 1.9]{olander2025gerbestrigonalizablegroupschemes}), or normal tame algebraic stacks with finite diagonal of dimension $\leq 2$ over a field (see \cite[Thm. 1]{SidRes}). Note that there is no known example of a finite-type algebraic stack with finite diagonal which is not a global quotient stack.

For stacks with infinite stabilizers: torsion $\mathbb{G}_m$-gerbes (or $\mu_n$-gerbes, for that matter) over schemes with an ample line bundle (see \cite[Thm. 3.6]{EHKV} and \cite[Thm. 4.2.1]{MR4304038}) are always global quotient stacks. In fact, such gerbes can be killed after a finite locally free cover (apply \cite[Cor. 4.5]{oneres} to a choice of $\mu_n$-gerbe lying above the chosen $\mathbb{G}_m$-gerbe). On the other hand, non-torsion $\mathbb{G}_m$-gerbes are not global quotient stacks, even though they are so locally on $S$. In contrast to the multiplicative-type setting, this does not occur for unipotent gerbes over bases with the resolution property (see \cite[Thm. 5.5 (1)]{bragg2025unipotentmorphisms}): if they are global quotient stacks locally, they are so globally. 
\end{Example}

To show that an algebraic stack is a global quotient, one must exhibit a vector bundle on which the stabilizers act faithfully (see, e.g., \cite[Lem. 2.12]{EHKV}). Such vector bundles are called \emph{faithful}. 

\begin{proposition} (\cite[Lem. 2.4(1)]{olander2025gerbestrigonalizablegroupschemes}) \label{thm:finiteflatquotient} Let $f\colon Y \to X$ be a finite locally free surjective morphism of algebraic stacks. If $V$ is a faithful vector bundle on $Y$ of positive (locally constant) rank, then $f_*V$ is a faithful vector bundle on $X$. \end{proposition}

Note that the converse is false, as noted by the following important example.

\begin{Example} \label{ex:dualunivtrick} Let $G/S$ be a finite locally free commutative group scheme and let $T=G^{\vee}=\underline{\mathrm{Hom}}(G,\mathbb{G}_m)$ denote its Cartier dual. The universal character $G \times_S T \to \mathbb{G}_m$ determines a line bundle $L$ on $BG_T$ given by pulling back the tautological representation of $\mathbb{G}_{m,T}$. However, $L$ is not faithful in general, since over the identity section of $T$ it corresponds to the trivial representation. However, if we denote by $f$ the finite locally free cover $BG_T \to BG$ then $f_*L$ is a faithful vector bundle. In fact, $f_*L$ corresponds to the dual regular representation of $G$ on $\mathcal{O}_T$. \end{Example}

An interesting feature of Question \ref{q:brbr'} when $X/S$ is an abelian torsor, is that one is naturally led  to study certain algebraic stacks \emph{over $S$} (compare with Theorem \ref{thm:EHKVquotient}, where stacks over $X$ are considered). Indeed, we will show that one can kill cohomological Brauer classes by finite locally free covers if we have an affirmative answer to the following.

\begin{Question} \label{q:finiteflatgerbes} Fix a finite locally free commutative group scheme $G/S$ over a quasi-compact and separated scheme $S$, is every $G$-gerbe a global quotient stack? \end{Question}

This question is interesting in its own right, especially in positive and mixed characteristics and we will give a complete answer when $S$ admits an ample line bundle (see Theorem \ref{thm:finiteflatquotientstacks}).

\section{Azumaya algebras in the presence of a relatively ample line bundle} \label{sec:3}

In \cite{MR311664}, Hoobler shows that if $S$ is a reduced, geometrically unibranch scheme with $\ell \in \mathcal{O}_S^{\times}$, and $A/S$ is an abelian scheme, then $H^2_N(A,\mathbb{G}_m)[\ell] \subset \mathrm{Br}(A)$ (see \cite[Cor. 2.6, Thm. 3.3]{MR311664}). However, by a result of Grothendieck (see \cite[pg. 258]{MR1608802}) this forces $A/S$ to admit a relatively ample line bundle. In this section, we show that Hoobler's result can be viewed as a special case of a more general phenomenon. Roughly, we show that for many pointed smooth proper $X/S$ with a relatively ample line bundle we have $H_N^2(X,\mathbb{G}_m)[\ell] \subset \mathrm{Br}(X)$ if $\ell$ is invertible on $S$. 

We introduce some notation: let $\mathcal{P}ol^{\Lambda}$ denote the moduli stack of pairs $(X/S,\lambda)$ where $X/S$ is a proper smooth morphism and $\lambda \in \mathrm{Pic}_{X/S}(S)$ is \'etale-locally represented by a relatively ample line bundle (see, e.g., \cite[3.1]{Javanpeykar_Loughran_Mathur_2024}). We say that a pair $(X/S,\lambda)$ is \emph{admissible} if $S \to \mathcal{P}ol^{\Lambda}$ factors through a substack $\mathcal{M}$ with finite diagonal and quasi-projective coarse moduli space. 

\begin{Theorem}\label{thm:relample}
Let $S$ be a quasi-compact and quasi-separated (qcqs) scheme, $f\colon X\to S$ a smooth proper morphism with geometrically connected fibers, $e\colon S\to X$ a section, $L$ an $f$-ample line bundle, $n \geq 1$ an integer with $n \in \mathcal{O}_S^{\times}$, and fix $\alpha\in H^2_N(X,\mu_n)=\mathrm{Ker}[e^*\colon H^2(X,\mu_n) \to H^2(S,\mu_n)]$. If $(X/S,\lambda_L)$ is admissible, then the image of $\alpha$ in $H^2(X,\mathbb{G}_m)$ lies in $\Br(X)$.
\end{Theorem}

\begin{proof} By standard approximation reductions, we may assume that $S$ is finite-type over $\mathbb{Z}[n^{-1}]$. Since $(X,\lambda_L)$ is admissible, it corresponds to a classifying morphism $S \to \mathcal{M}$ where $\mathcal{M}$ is a moduli stack with finite diagonal and which has quasi-projective coarse moduli space. Moreover, $\mathcal{M}$ is a global quotient stack (see, for instance, the proof of \cite[Prop. 4.2.1]{zbMATH05885264}). Therefore there is a finite locally free cover $T\to\mathcal{M}$ where $T$ is a quasi-projective scheme (use \cite[Thm. 4.4]{oneres} to produce this $T$). Moreover, $T$ carries the pullback of the universal family $f_T\colon X_T \to T$. Replacing $S$ by $S\times_{\mathcal{M}}T$, we may assume there is a morphism $g\colon S\to T$ with $X\cong X_T\times_T S$. Note that by replacing $T$ with the scheme $X_T$, we may further assume that the family $X_T/T$ admits a section. Indeed, by \cite[Thm. 3.6]{EHKV} a cohomological Brauer class is geometric if it is so after a flat projective cover. 

Let $b\in H^0(S,R^2f_*\mu_n)$ be the image of $\alpha$ under the natural map $H^2(X,\mu_n) \to H^0(S,R^2f_*\mu_n)$. The locally constant constructible sheaf $R^2f_{T*}\mu_n$ is represented by a finite étale $T$-scheme $E\to T$ since $X_T/T$ is smooth (see \cite[XVI, Cor. 2.2]{zbMATH03537608}). Since $R^2f_*\mu_n=g^{-1}R^2f_{T*}\mu_n$, the section $b$ is the same as a $T$-morphism $S\to E$, and $b$ is the pullback of the universal section $b_E$ over $E$. Replace $T$ by $E$, which is still quasi-projective, so that the universal section is now denoted $b_T$ and so that we have $b=g^*b_T$.

Consider the image of $b_T$ in the map appearing on the second page of the Leray spectral sequence for $f_T$ 
\[d_2\colon H^0(T,R^2f_{T*}\mu_n) \to H^2(T,R^1f_{T*}\mu_n).\] 

\noindent Since $R^1f_{T*}\mu_n$ is represented by a finite \'etale group scheme, $d_2(b_T)$ is represented by a Deligne-Mumford gerbe, which is a global quotient stack (see \cite[Cor. 4.8]{olander2025gerbestrigonalizablegroupschemes}). Thus, applying \cite[Thm. 4.4]{oneres} again, we may replace $T$ by a finite locally free cover $T'$ and $S$ by $S\times_T T'$ so that $d_2(b_T)=0$. Using the Leray spectral sequence one sees that there is a $\gamma\in H^2(X_T,\mu_n)$ lifting $b_T$.

Consider the class $r=g^*\gamma-f^*e^*g^*\gamma$, and note that it lies in $H^2_N(X,\mu_n)$ and that it maps to $g^*b_T$ in $H^0(S,R^2f_*\mu_n)$ (since any class pulled back from $S$ vanishes \'etale-locally on $S$). Therefore, the class $\alpha-r \in H^2_N(X,\mu_n)$ maps to $b-g^*b_T=0$ in $H^0(S,R^2f_*\mu_n)$. So it comes from $H^1(S,R^1f_*\mu_n)$, i.e.\ from a torsor under the finite étale group scheme representing $R^1f_*\mu_n$. This torsor is trivial after replacing $S$ with its total space, so we get $\alpha=r$. Since $X_T$ is quasi-projective, Gabber's theorem shows that the images of $g^*\gamma$ and $f^*e^*g^*\gamma$ in $H^2(X,\mathbb{G}_m)$ all lie in $\Br(X)$ (by pulling back the corresponding Azumaya algebras on $X_T$). Hence the image of $\alpha=r$ lies in $\Br(X)$, as desired.
\end{proof}

\begin{Example} \label{ex:agd} Let $S$ be a qcqs scheme. If $A/S$ is an abelian scheme with a polarization then there is a relatively ample line bundle $L$ on $A/S$ such that $(A/S,\lambda_L)$ is admissible. This uses the fact that $\mathcal{A}_{g,d}$ is a separated Deligne-Mumford stack with quasi-projective moduli space over $\mathbb{Z}$ (see \cite[Thm 2.1.11]{zbMATH06092083}). Thus, the argument above supplies a different proof of Hoobler's result: if $e \in A(S)$ is the identity section, and $n \in \mathcal{O}_{S}^{\times}$, then $\mathrm{Ker}(e^*)[n] \subset H^2(A,\mathbb{G}_m)[n]$ lies in $\mathrm{Br}(A)$. \end{Example} 

One can apply the theorem above to get analogous results for many kinds of fibrations, not just abelian schemes.

\begin{Example} \label{ex:pol} Other examples of substacks of $\mathcal{P}ol^{\Lambda}$ are the moduli spaces of $K3$ surfaces with a degree $2d$ polarization $\mathcal{M}_{2d}$ in characteristic zero (see, e.g. the discussion before \cite[Prop. 4.3.11]{MR2263236}). Since $\mathcal{M}_{2d}$ has quasi-projective coarse moduli space we obtain another application of Theorem \ref{thm:relample}: if $X/S$ is a polarized $K3$ surface over a qcqs $\mathbb{Q}$-scheme $S$ with a section $s \in X(S)$, then $\mathrm{Ker}[s^*\colon H^2(X,\mathbb{G}_m)_{\mathrm{tors}} \to H^2(S,\mathbb{G}_m)]$ lives in $\mathrm{Br}(X)$.\end{Example}

\section{Continuous flat cohomology} \label{sec:flatcontcoho}

Our arguments will require an understanding of the flat cohomology of a formal scheme. In order to define this, we will use a flat analog of continuous \'etale cohomology developed by Jannsen in \cite{Jannsen}. Given a scheme $S$, we let $\mathrm{Sh}_S$ denote the abelian category of (abelian) sheaves on the big fppf site of $S$. If we have a directed system of closed immersions
\[S_0 \hookrightarrow S_1 \hookrightarrow S_2 \hookrightarrow \dots\]
this induces an inverse system of abelian categories
\[\dots \to \mathrm{Sh}_{S_n} \to \mathrm{Sh}_{S_{n-1}} \to \mathrm{Sh}_{S_{n-2}} \dots \]
given by pull back. Denote by ${\invlim}_n \mathrm{Sh}_{S_n}$ the category consisting of $(F_n,\phi_n)$ where $F_n \in \mathrm{Sh}_{S_n}$ and $\phi_n\colon F_n \to (i_{n-1,n})_*F_{n-1}$ a morphism in $\mathrm{Sh}_{S_{n}}$ where $i_{n-1,n}\colon S_{n-1} \to S_n$ is the inclusion, $\phi_0=0$, and the morphisms between $(F_n,\phi_n)$ and $(G_n,\psi_n)$ are sequences of morphisms $(f_n)\colon (F_n) \to (G_n)$ which are compatible with the $\phi_n$ and $\psi_n$. When the morphisms are not relevant to the discussion we will write $(F_n)$ instead of $(F_n,\phi_n)$.

When $S_n=X_n$ are thickenings making up a formal scheme $\mathfrak{X}$, the category ${\invlim}_n \mathrm{Sh}_{S_n}$ may be thought of as the category of abelian sheaves on (the big flat site of) $\mathfrak{X}$. The following proposition shows that we can obtain a good theory of cohomology on $\mathfrak{X}$.

\begin{proposition} \label{prop:catnice} The category $\cC={\invlim}_n \mathrm{Sh}_{S_n}$ satisfies the following
\begin{enumerate}
\item $\cC$ is an abelian category with enough injectives, and
\item An object $(F_n,\phi_n)$ in $\cC$ is injective if and only if $F_n$ is an injective object of $\mathrm{Sh}_{S_n}$ and $\phi_n$ is a split surjection for each $n\geq 0$. 
\end{enumerate}
\end{proposition}

We omit the proof, the interested reader may consult \cite[Lem. 5.1]{ribeiro2025extensionsabelianschemesadditive}. Now note that if $(G_n,\phi_n)$ is an element of $\cC$, then the $\phi_n$ give the collection of abelian groups $\Gamma(S_n,G_n)$ the structure of an inverse system of abelian groups
\[\dots \to \Gamma(S_n,G_n) \to \Gamma(S_{n-1},G_{n-1}) \to \dots\]
The proposition above allows us to make the following definition.

\begin{definition} Let $(S_n)$ be as above, we denote by $R\Gamma_{\mathrm{cont}}((S_n),-)$ the derived functor of the functor
\[\Gamma_{\mathrm{cont}}((S_n),-)\colon {\invlim}_n \mathrm{Sh}_{S_n} \to \mathrm{Ab}\]
which sends $(G_n,\phi_n) \mapsto \invlim \Gamma(S_n,G_n)$. The $i$th cohomology group of this complex of abelian groups will be denoted by $H^i_{\mathrm{cont}}((S_n),(G_n))$ and we call it the $i$th \emph{continuous cohomology} of $(G_n,\phi_n)$ on $(S_n)$. \end{definition}

\begin{remark} The continuous cohomology functor can be written as a composition
\[R\Gamma_{\mathrm{cont}}((S_n),-)=R\invlim \circ (R\Gamma(S_n,-))\colon D^+({\invlim}_n \mathrm{Sh}_{S_n}) \to D^+(\mathrm{Ab}^{\mathbb{N}}) \to D^+(\mathrm{Ab})\]
since $\Gamma_{\mathrm{cont}}((S_n),-)=\invlim \circ (\Gamma(S_n,-))$ and $(\Gamma(S_n,-))$ sends injectives in $\invlim_n \mathrm{Sh}_{S_n}$ to injectives in $\mathrm{Ab}^{\mathbb{N}}$. Indeed, by Proposition \ref{prop:catnice}, an injective $(F_n,\phi_n)$ in $\invlim_n \mathrm{Sh}_{S_n}$ must consist of injective sheaves $F_n$ and split surjections $\phi_n\colon F_n \to (i_{n-1,n})_*F_{n-1}$ for every $n$. Thus, $(H^0(S_n,F_n),H^0(\phi_n))$ is an injective object of $\mathrm{Ab}^{\mathbb{N}}$ by \cite[Prop. 1.1]{Jannsen}. Therefore using the composition of functors spectral sequence and the fact that $\invlim^p=0$ for $p\geq 2$ (on $\mathrm{Ab}^{\mathbb{N}}$) we obtain the following Milnor exact sequences for every $i\geq 1$.
\begin{equation} \label{eqn:Milnor0}
0 \to {\invlim}_n^1H^{i-1}(S_n,G_n) \to H^{i}_{\mathrm{cont}}((S_n),(G_n)) \to \invlim_n H^{i}(S_n,G_n) \to 0
\end{equation}
\end{remark}

\begin{Situation} \label{sit:main} Let $A$ be an $I$-adically complete Noetherian ring, and let $f\colon X \to \Spec A$ be proper, and let $G/X$ be a commutative group scheme. In this case, set $S_n=X_n=X \times_A A/I^{n+1}$ and $G_n=G \times_X X_n$. We will denote by $\mathfrak{X}$ the formal scheme associated to $X_0$ in $X$. \end{Situation}

\begin{definition} \label{def:contcohoformal} Notation as in Situation \ref{sit:main}, then we define
\[R\Gamma(\mathfrak{X},G)=R\Gamma_{\mathrm{cont}}((X_n),(G_n))\]
and the cohomology of $G$ over the formal scheme $\mathfrak{X}$ is defined to be
\[H^i(\mathfrak{X},G)=H^i_{\mathrm{cont}}((X_n),(G_n)).\]
\end{definition}

Combining Definition \ref{def:contcohoformal} with (\ref{eqn:Milnor0}), given a situation as in \ref{sit:main} we obtain Milnor-type sequences for every $i \geq 0$:
\begin{equation} \label{eqn:Milnor}
0 \to {\invlim}^1H^{i-1}(X_n,G_n) \to H^{i}(\mathfrak{X},G) \to \invlim H^{i}(X_n,G_n) \to 0
\end{equation}

When $i=1$ and $i=2$ there are geometric interpretations of $H^i_{\mathrm{cont}}((X_n),(G_n))$ involving torsors and gerbes. Given a morphism of abelian sheaves $H\to G$, we use the notation ${-}\times^H G$ for the extension of structure group for torsors and gerbes: it yields a $G$-torsor (resp. a banded $G$-gerbe) when applied to an $H$-torsor (resp. a banded $H$-gerbe), see, e.g., \cite[Prop. III.1.4.6 (i), Cor. IV.3.1.8]{giraud}.

\begin{definition} Let $(G_n,\phi_n)$ be an object of the category ${\invlim}_n \mathrm{Sh}_{X_n}$.  \begin{enumerate} 

\item \label{conttorsor} A $(G_n,\phi_n)$-\emph{torsor} on $(X_n)$ is the data of $G_n$-torsors $P_n \to X_n$ for each $n \geq 0$
and $G_n$-equivariant isomorphisms $\psi_n\colon P_{n+1}|_{X_n}\times^{G_{n+1}|_{X_n}}G_n\to P_n$ (here extension of structure group uses the map $G_{n+1}|_{X_n} \to G_n$ adjoint to $\phi_{n+1}$), for every $n$. An \emph{isomorphism of $(G_n)$-torsors} $(P_n,\psi_n) \to (P'_n,\psi_n')$ consists of the data of $G_n$-equivariant isomorphisms $f_n\colon P_n \to P'_n$ which are compatible with $\psi_n$ and $\psi_n'$ for every $n \geq 0$. 

\item \label{contgerbe} A \emph{banded $(G_n, \phi_n)$-gerbe} is the data of a banded $G_n$-gerbe $\mathcal{X}_n\to X_n$ for each $n \geq 0$ and an isomorphism of banded gerbes $\psi_n\colon\mathcal{X}_{n+1}|_{X_n}\times^{G_{n+1}|_{X_n}}G_n\to \mathcal{X}_n$ (here extension of structure group uses the map $G_{n+1}|_{X_n} \to G_n$ adjoint to $\phi_{n+1}$), for every $n$. An \emph{isomorphism of banded $(G_n)$-gerbes} $(\mathcal{X}_n,\psi_n) \to (\mathcal{X}'_n,\psi_n')$ consists of the data of $G_n$-banded isomorphisms $f_n\colon \mathcal{X}_n \to \mathcal{X}_n'$ which are 2-compatible with $\psi_n$ and $\psi_n'$ for every $n \geq 0$.
\end{enumerate}
\end{definition}

It is well-known that the set of
isomorphism classes of $G$-torsors over a scheme $X$, (resp. banded $G$-gerbes over $X$),
forms an abelian group which is naturally isomorphic to $H^1(X,G)$ (resp.
$H^2(X,G)$).
The following analogous statement also holds for $(G_n)$-torsors and gerbes. 

\begin{proposition} \label{formalabeliancoho} Let $(G_n, \phi_n)$ denote an object of the category ${\invlim}_n \mathrm{Sh}_{X_n}$ associated to the sequence $(X_n)$ of closed immersions $X_0 \hookrightarrow X_1 \hookrightarrow \dots$.
Then the isomorphism classes of $(G_n)$-torsors on $(X_n)$ are naturally identified
with $H^1_{\mathrm{cont}}((X_n),(G_n))$, and the
isomorphism classes of banded $(G_n)$-gerbes on $(X_n)$ are naturally identified
with $H^2_{\mathrm{cont}}((X_n),(G_n))$.
\end{proposition}

To see this one may use Prop. \ref{prop:catnice} (2) to deduce the triviality of all
$(I_n)$-torsors and banded $(I_n)$-gerbes for injective objects $(I_n)$.
The proof of Proposition \ref{formalabeliancoho} can then be seen as a straightforward extension of the arguments in \cite[Rem.\ III.3.5.4, Thm.\ IV.3.4.2]{giraud} and we omit the proof. 

We end this section with a flat analog of the formal injectivity result from \cite[Prop. 3.2]{kresch2023formal}. 

\begin{Theorem} \label{thm:formalinj} Fix a Noetherian $I$-adically complete ring $A$ and let $\mathfrak{X}$ denote the formal scheme associated to a proper $A$-scheme $X$, as in Situation \ref{sit:main}. Suppose that $G \to X$ is a commutative flat quasi-affine $X$-group scheme of finite presentation, then the following natural map is injective:
\[H^2(X,G) \to H^2(\mathfrak{X},G)\] 
\end{Theorem}

\begin{proof} Let $\mathfrak{H} \to X$ be a gerbe on $X$ banded by $G$ and suppose that $\mathfrak{H}|_{\mathfrak{X}} \to \mathfrak{X}$ is a trivial formal gerbe. It suffices to show $\mathfrak{H}/X$ is trivial as well. Note that $\mathfrak{H}$ has quasi-affine diagonal so we may apply \cite[Thm. 8.4]{MR4009673} to algebraize a section of $\mathfrak{H}|_{\mathfrak{X}} \to \mathfrak{X}$ and obtain a trivialization of $\mathfrak{H}/X$ (see, e.g. \cite[Lem. 3.1]{kresch2023formal}). \end{proof}

\begin{remark} \label{rem:formalinjnonab} Theorem \ref{thm:formalinj} has a non-abelian analogue. Indeed, the same argument shows that for any quasi-affine, finitely presented, flat group scheme $G \to X$, a gerbe over $X$ banded by $G$ is neutral if it admits a compatible system of sections over the $X_n$. \end{remark}

\section{Abelian schemes and their torsors} 

We begin by recalling the following well-known definition:

\begin{definition} If $k$ is a field, then a proper, connected, and smooth group scheme $A/\Spec k$ is called an \emph{abelian variety}. If $S$ is a scheme, a proper, smooth $S$-group algebraic space of finite presentation $A/S$ is an \emph{abelian scheme} if all its geometric fibers are abelian varieties. \end{definition} 

\begin{remark} \label{rm:abspacesschemes} It is a consequence of the definition that abelian schemes are both commutative and schematic  (see, e.g., \cite[Prop. 6.5]{GIT} and \cite[Thm. 1.9(a)]{MR1083353}). \end{remark}

These objects are ubiquitous in algebraic geometry. For instance, consider the following construction.

\begin{remark} If $f\colon X \to S$ is a proper flat morphism of schemes of finite presentation with $f_*\mathcal{O}_X \cong \mathcal{O}_S$ universally, then the sheaf on the big \'etale site $R^1f_*\mathbb{G}_m$ is representable by an algebraic space $\mathrm{Pic}_{X/S} \to S$ called the \emph{Picard scheme} (this is abusive notation as $\mathrm{Pic}_{X/S}$ may be a non-schematic algebraic space). Recall that a line bundle $L$ on a fiber $X_s$ is said to be \emph{algebraically trivial} if both $L$ and $\mathcal{O}_{X_s}$ appear as fibers of a line bundle on $(X_s)_T$ for some connected scheme $T$ of finite-type. By definition, sections of $\mathrm{Pic}_{X/S}$ are \'etale locally on $S$ representable by line bundles on $X$, and we define a subfunctor $\mathrm{Pic}_{X/S}^{0} \subset \mathrm{Pic}_{X/S}$ to be those which are locally representable by line bundles which are algebraically trivial on all the fibers of $X/S$ (see, e.g. \cite[Def. 4.1]{kresch2023formal}). This subfunctor is representable by an abelian scheme  whenever (1) $S$ is a Noetherian $\mathbb{Q}$-scheme and $X/S$ has normal fibers, or (2) $X/S$ has geometric fibers which have the structure of an abelian variety. \end{remark}

That $\mathrm{Pic}_{X/S}^0$ is an abelian $S$-scheme when $X/S$ is an abelian scheme is an important fact in the theory of abelian varieties.

\begin{remark} \label{rem:abeliandual} Recall that abelian schemes $A/S$ admit a theory of duality: define the dual as $A^{\vee}=\mathrm{Pic}^0_{A/S}$, observe that there is a (universal) line bundle $L_u$ on $A \times_S A^{\vee}$, and then one can show that the natural map $A \to \mathrm{Pic}_{A^{\vee}/S}$ sending $x \mapsto x^*L_u$ maps $A$ isomorphically onto $A^{\vee \vee}$. \end{remark}

It is well known that abelian varieties admit ample line bundles, however abelian schemes need not have such bundles.

\begin{Example} \label{ex:nonprojabsch} Raynaud has given examples of non-quasiprojective abelian schemes over a base $S$ even when $S$ is the spectrum of a local ring (see \cite[Ch. XII, Sec. 2-5]{zbMATH03310648}). However, when $S$ is a locally Noetherian normal scheme (or, more generally, geometrically unibranch and reduced) it is known that every abelian scheme over $S$ admits a relatively ample line bundle by a result of Grothendieck (\cite[Ch. XI, Thm. 1.4]{zbMATH03310648} and \cite[p 258]{MR1608802}). \end{Example} 

If $T/S$ is a torsor under a flat group scheme of finite type $G/S$, then the geometric fibers of $T/S$ must be isomorphic to those of $G/S$. However, this fiberwise necessary condition is usually not strong enough to imply $T$ is fppf-locally isomorphic to $G$, let alone admit the structure of a $G$-torsor (see, e.g. \cite[Remark 4]{zbMATH06339822}, or \cite[Ex. 5.21]{bragg2025unipotentmorphisms}). A remarkable property of abelian schemes $A/S$ is that this necessary condition is enough to detect abelian torsors (see also \cite[Prop. 2.1]{MR4502602}).

\begin{proposition} \label{prop:fiberwise} Fix a scheme $S$ and let $T$ be a proper and smooth $S$-algebraic space of finite presentation. Then the following first two statements are equivalent.
\begin{enumerate} \item $T/S$ is an $A$-torsor for some abelian scheme $A/S$ (in fact, $A=(\mathrm{Pic}^0_{T/S})^{\vee}$).
\item For every geometric point $\bar{s}\colon \Spec \bar{k} \to S$, the fiber $T_{\bar{s}}$ admits the structure of an abelian variety.  
\end{enumerate}
\end{proposition}

\begin{proof} It is clear that $(1) \Rightarrow (2)$ so it remains to show $(2) \Rightarrow (1)$. By standard approximation methods, we may assume that $S$ is a finite-type $\mathbb{Z}$-scheme, and that it is connected. Now we apply \cite[Thm. 5.3]{zbMATH07787971} to see that there is an abelian scheme $A/S$ along with an $S$-action of $A$ on $T$ making it into an $A$-torsor. By double duality and \cite[Prop. 5.5]{zbMATH07787971} we see that $A=(\mathrm{Pic}^0_{T/S})^{\vee}$.\end{proof}

\begin{Example} \label{ex:genus1} The above result is easy to see in the dimension $1$ setting. Let $T/S$ be a smooth genus $1$ curve, then there is a natural isomorphism of $S$-algebraic spaces $T \to \mathrm{Pic}^1_{T/S}$ which sends $(p \colon S' \to T_{S'}) \mapsto \mathcal{O}_{T_{S'}}(p(S'))$. Moreover, $\mathrm{Pic}^1_{T/S}$ is naturally a torsor under $\mathrm{Pic}^0_{T/S}$ (which is canonically isomorphic to $(\mathrm{Pic}^0_{T/S})^{\vee}$). \end{Example}

\begin{Example} \label{ex:universalcubicorder3} Let $T$ denote the universal plane cubic over $\mathbb{P}^9_{\mathbb{Z}}$. Consider the locus on this projective space where $T$ is smooth, call this $S \subset \mathbb{P}^9_{\mathbb{Z}}$, so that $T_S/S$ is a smooth genus $1$ curve and is therefore a torsor under the elliptic curve $J=(\mathrm{Pic}_{T_S/S}^0)^{\vee}=\mathrm{Pic}^0_{T_S/S}$ by Proposition \ref{prop:fiberwise}. We claim that it is not trivial. Indeed, a section of $T_S/S$ would give a divisor $D \subset T$ and, arguing for a contradiction, we show that any divisor on $T$ must have degree divisible by $3$ on the fibers of $T/\mathbb{P}^9$. 

We may realize $T$ as the incidence correspondence:
\[T=\{(p,[C])| p \in C\} \subset \mathbb{P}^2 \times \mathbb{P}^9\]
and the projection onto $\mathbb{P}^2$ allows one to write $T$ as $\mathbb{P}(E)$ for a rank $9$ vector bundle $E$ on $\mathbb{P}^2$. Thus, since $\mathrm{Pic}(\mathbb{P}(E))=\mathbb{Z}\pi_1^*\mathcal{O}_{\mathbb{P}^2}(1)|_T \oplus \mathbb{Z}\pi_2^*\mathcal{O}_{\mathbb{P}^9}(1)|_T$ we see that the divisors of $T$ intersect the fibers of $T/\mathbb{P}^9$ in divisors of multiples of $3$.
\end{Example}

The following proposition gives a projectivity criterion for abelian torsors.

\begin{proposition} \label{prop:charprojtorsor} Fix a qcqs scheme $S$. Let $A/S$ denote an abelian scheme and suppose $T/S$ is an $A$-torsor. Consider the following statements.

\begin{enumerate} \item $T$ admits an ample line bundle $M$. 
\item $T$ is trivialized by a finite locally free surjective morphism $f\colon S' \to S$. 
\item The class of $T$ in $H^1(S,A)$ is torsion. \end{enumerate}

\noindent Then $(1) \Rightarrow (2) \Leftrightarrow (3)$. Moreover, if $A$ admits an ample line bundle, then $(3) \Rightarrow (1)$.
\end{proposition}

\begin{proof} A relative version of the equivalence (1) $\Leftrightarrow$ (3) is due to Raynaud and can be found in \cite[Prop. XIII 2.3]{zbMATH03310648}. Here we give a different argument which passes through (2), which is the most important statement for us.

By standard approximation methods, we may suppose that $S$ is a finite-type $\mathbb{Z}$-scheme. We may also work one component of $S$ at a time, so we assume it is connected. Now we may use a power of $M$ to embed $T \subset \mathbb{P}^n_{\mathbb{Z}}$. Note that $T \to S$ has constant fiber dimension, $r>0$, with smooth geometrically connected fibers. Therefore, by \cite[Prop. 4.3]{oneres} (taking $C=\emptyset$) there is a finite flat morphism $\Spec B \to \Spec \mathbb{Z}$ and a hypersurface $H \subset \mathbb{P}^n_B$ such that the intersection $H \cap T_B \to S_B$ has constant fiber dimension $r-1$, and does not contain any component of $C_B$. Note that $H \cap T_B \to S_B$ has Cohen-Macaulay fibers (since they are local complete intersections), and flat (by the local criterion of flatness). We may repeat this process $r-1$ more times to obtain a finite flat $S' \to S$ cover (say of degree $n$) such that $T_{S'} \to S'$ admits a section. To show $(2) \Rightarrow (3)$, let $n$ denote the degree of the splitting cover, use the existence of trace map (see \cite[Exp. XVII (Deligne), Thm. 6.3.15(iv)]{zbMATH03387252}) to factor the multiplication by $n$ map 
\[[n]\colon A \to \underline{\mathrm{Res}}_{S'/S}(A) \xrightarrow{\mathrm{Tr}_f} A\]
and by applying the functor $H^1(S,-)$ we see that $T$ must be torsion if it is split by $S'$. Assume (3), then if $T$ is killed by $n$, there is finite flat morphism $T \to A$ equivariant for the multiplication by $n$ map on $A$. From this we obtain (2): pullback the identity section to obtain a finite surjective locally free morphism $S' \to S$ with an $S$-map to $T$. It also implies (1): if $A$ admits an ample line bundle, the pull-back of this line bundle via $T \to A$ yields an ample line bundle on $T$.  \end{proof}

\begin{remark} \label{rem:torsortorsionregular} By \cite[XIII, Prop. 2.6 (ii)]{zbMATH03310648} if $S$ is regular, and $A/S$ is an abelian scheme, then any $A$-torsor admits a relatively $S$-ample line bundle. On the other hand there are examples of non-torsion (and therefore, non-quasiprojective) abelian torsors even when $S$ is normal. Indeed, see \cite[XIII, Ex. 3.2, Rem. 3.1(b)]{zbMATH03310648} for an example of a genus $1$ curve which is a non-schematic algebraic space. \end{remark}

To close this section we give an example of an abelian torsor which does not admit an ample line bundle but which does admit cohomological Brauer classes. In fact, it is precisely the lack of an ample line bundle that induces non-trivial Brauer classes.

\begin{Example} \label{ex:unpolarizeddeformation} In \cite[Rem. XII.4.2]{zbMATH03310648} there is an example of a non-projective $g$-dimensional abelian scheme ($g \geq 2$) $A/S$ over $S=\Spec \mathbb{C}[\epsilon]$ (here, as usual, $\epsilon^2=0$). Let $A_0/\mathbb{C}$ be its closed fiber. Since $\mathrm{Pic}^0_{A/S}$ is smooth, the non-projectivity of $A$ implies that $\mathrm{Im}[\mathrm{Pic}(A) \to \mathrm{NS}(A_0)]=\mathrm{NS}(A) \to \mathrm{NS}(A_0)$ is a proper inclusion and remains so upon tensoring with any $\mathbb{Z}/n$ with $n \geq 2$. Indeed, by standard deformation theory the cokernel embeds into a $\mathbb{C}$-vector space, and is therefore torsion-free. As such, the following exact sequence
\[0 \to \mathrm{Pic}(A)/n \to H^2(A,\mu_n) \to H^2(A,\mathbb{G}_m)[n] \to 0\]
along with the isomorphism $H^2(A,\mu_n) \cong H^2(A_0,\mu_n)$ (by the proper base change theorem as in, e.g., \cite[Cor. VI.2.7]{milneetale}) shows $\mathrm{Br}'(A) \to \mathrm{Br}'(A_0)$ has a non-trivial kernel. \end{Example}

\section{Theorem of the cube for abelian schemes} \label{sec:thmofcube}

In this section we extend the results of Hoobler from \cite{MR311664}. We fix some notation: if $A_1,A_2,A_3$ are abelian $S$-schemes with identity section $e_i$ then consider the maps $s_{ij}\colon A_i \times_S A_j \to A_1 \times_S A_2 \times_S A_3$ which include $A_i \times_S A_j$ as the $i$th and $j$th coordinate where $(i,j) \in J=\{(1,2),(2,3),(1,3)\}$. For instance, $s_{12}=(\mathrm{id},\mathrm{id},e_3)$ is the inclusion of the subscheme $A_1 \times_S A_2 \times S$. The following comes from \cite[pg. 57, Remark]{MR311664}.

\begin{Theorem}  \label{thm:Hoobler} (Hoobler) Let $S$ be a locally Noetherian scheme, suppose $p_i \colon A_i \to S$ is an abelian scheme for $1 \leq i \leq 3$, and suppose $\ell \in \mathcal{O}_{S}^{\times}$ is a prime and $m \in \mathbb{N}$. Then the map
\[\prod_{(i,j) \in J} H^2(s_{ij},\mu_{\ell^m})\colon H^2(A_1 \times_S A_2 \times_S A_3,\mu_{\ell^m}) \to \prod_J H^2(A_i \times_S A_j,\mu_{\ell^m})\]
is injective. In other words, the functor $H^2(-,\mu_{\ell^m})$ on the opposite category of abelian $S$-schemes is quadratic (see Section \ref{sec:quadratic} for a discussion of this notion).

\end{Theorem}
 
\noindent Using this one may prove the following result.

\begin{corollary} \label{cor:hooblercor} (Hoobler) Let $S$ be a locally Noetherian scheme, and suppose $\ell \in \mathcal{O}_{S}^{\times}$ is a prime, then the functor $H^2(-,\mathbb{G}_m)(\ell)$ on the opposite category of abelian $S$-schemes is quadratic. \end{corollary}

\begin{remark} \label{rem:hoobleralready} The result of Corollary \ref{cor:hooblercor} is stated by Hoobler under additional hypotheses (e.g. when $S$ is reduced and geometrically unibranch in \cite[Cor. 2.6]{MR311664}). However, the key ingredient, Theorem \ref{thm:Hoobler}, already appears in \cite[pg. 57, Remark]{MR311664} and Corollary \ref{cor:hooblercor} only requires formal input from the theory of quadratic functors (see Example \ref{ex:quadex}), so we attribute it to him. \end{remark}

The remainder of this section will establish the theorem of the cube for $H^2(-,\mathbb{G}_m)$. In particular, we show that the hypothesis that $\ell \in \mathcal{O}_S^{\times}$ can be omitted. We introduce some notation: if $F$ is a contravariant functor from a full subcategory of the category of $S$-algebraic spaces with a section $(X/S,s)$ to $\mathrm{Ab}$ then we set $F_N(X/S,s)=\mathrm{Ker}[F(s)\colon F(X) \to F(S)]$. We begin with a lemma which is surely well-known but which we include for lack of a suitable reference. 

\begin{lemma} \label{rem:dualityptorsion} Fix a scheme $S$, and let $A,B$ denote abelian $S$-schemes with identity section $e_A, e_B$ respectively. Moreover, let $H/S$ denote a finite locally free commutative group scheme and $n \in H^0(S,\mathbb{Z})$.

\begin{enumerate} \item The map $(A \times_S B)^{\vee}[n] \to A^{\vee}[n] \times_S B^{\vee}[n]$ induced by the immersions $(\mathrm{id}_A,e_B)\colon A \hookrightarrow A \times_S B$, and $(e_A,\mathrm{id}_B) \colon B \hookrightarrow A \times_S B$ is an isomorphism of $S$-group schemes. In particular, it induces a bijection: 
\[\mathrm{Hom}_{\mathrm{Grp}/S}(H,(A \times_S B)^{\vee}[n]) \xrightarrow{\sim} \mathrm{Hom}_{\mathrm{Grp}/S}(H,A^{\vee}[n]) \times \mathrm{Hom}_{\mathrm{Grp}/S}(H,B^{\vee}[n]).\]

\item The immersions $(\mathrm{id}_A,e_B), (e_A,\mathrm{id}_B)$ induce an isomorphism \[H^1_N(A\times_S B,H) \xrightarrow{\sim} H_N^1(A,H) \times H_N^1(B,H).\]
\end{enumerate}

\end{lemma}

\begin{proof} Note that the map $(A \times_S B)^{\vee} \to A^{\vee} \times_S B^{\vee}$ is a split epimorphism (since it admits a section induced by the projections $A \times_S B \to A$ and $A \times_S B \to B$) of abelian $S$-schemes of the same dimension. Thus, the section must be an isomorphism since it is finite and flat (by, e.g., \cite[Thm. 11.3.11]{EGAIV3}) of rank $1$ since it is so on fibers. The analogous result for $n$-torsion now follows and the bijection in statement (1) now follows. 

For the second part, apply \cite[Prop. 6.2.1]{zbMATH03330567} to $p\colon A \times_S B \to S$ (with $M=H^{\vee}$), to obtain a functorial isomorphism 
\[\mathrm{Hom}_{\mathrm{Grp}/S}(H^{\vee},\mathrm{Pic}_{A \times_S B/S}) \cong H^0(S,R^1p_*H) \]
and note that the latter is isomorphic to $H_N^1(A \times_S B,H)$ by the Leray spectral sequence for $p$ (here we are using that $H \to f_*f^* H$ is an isomorphism for any abelian scheme $f\colon C \to S$). Since $H^{\vee}$ is annihilated by its order, there is a section $n \in H^0(S,\mathbb{Z})$ which kills it, and so $\mathrm{Hom}_{\mathrm{Grp}/S}(H^{\vee},\mathrm{Pic}_{A \times_S B/S})$ is naturally isomorphic to $\mathrm{Hom}_{\mathrm{Grp}/S}(H^{\vee},\mathrm{Pic}_{A \times_S B/S}[n])$ and by part (1), this yields an isomorphism 
\[\mathrm{Hom}_{\mathrm{Grp}}(H^{\vee},\mathrm{Pic}_{A \times_S B/S}[n]) \cong \mathrm{Hom}_{\mathrm{Grp}/S}(H^{\vee},\mathrm{Pic}_{A/S}[n]) \times \mathrm{Hom}_{\mathrm{Grp}/S}(H^{\vee},\mathrm{Pic}_{B/S}[n])\]
which by \cite[Prop. 6.2.1]{zbMATH03330567} and the Leray spectral sequence is isomorphic to $H^1_N(A,H) \times H_N^1(B,H)$, as desired. \end{proof}

\begin{lemma} Let $f\colon X \to S$ be a proper morphism of schemes and suppose $G/X$ is a finite locally free commutative group scheme. Then the fppf sheaves $R^if_*G$ on $S$ are limit preserving for every $i \geq 0$. That is, if $\{T_{\lambda}\}_{\lambda \in I}$ is an inverse system of affine $S$-schemes, then the natural map $\mathrm{colim}_{\lambda \in I} R^if_*G(T_{\lambda}) \to R^if_*G(\lim_{\lambda \in I} T_{\lambda})$ is a bijection. \end{lemma}

\begin{proof} By definition, $R^if_*G$ is the (fppf) sheafification of the functor $F$ which sends $(T \to S) \mapsto H^i(X_T,G)$. Therefore, by \cite[Tag 049O]{stacks-project}, it suffices to show $F$ is limit preserving. Let $0 \to G \to H \to H' \to 0$ denote the Bégueri resolution of $G$, so that $H$ and $H'$ are smooth commutative affine group schemes over $X$. Taking cohomology over each $X_{T_\lambda}$ and noting that the fppf cohomology of $H,H'$ naturally coincides with their \'etale cohomology, we use the five-lemma and the exactness of filtered colimits to reduce to the case when $G$ is smooth and affine. Now the result follows from \cite[Exp. VII, Cor. 5.9]{zbMATH03375406}. \end{proof}

\begin{remark} \label{rem:similartoHoobler} Our intermediate goal is to prove the theorem of the cube for $H^2(-,\mu_m)$ without assuming that $m$ is invertible on the base scheme (compare with \cite[Thm. 2.4, Rem. on pp. 57–58]{MR311664}). A key tool will be the geometry of certain higher direct image sheaves in positive and mixed characteristic. \begin{enumerate}
\item By \cite[Exp. XVI, Cor. 2.2]{zbMATH03387252} if $f\colon X \to S$ is a smooth proper scheme and $m \in \mathcal{O}_S^{\times}$, then the fppf sheaves $R^if_*\mu_m$ are representable by finite \'etale group schemes. This is a key fact used in the proof of \cite[Thm. 2.4, Rem. on pp. 57–58]{MR311664} and when $m$ is not invertible on $S$ it no longer holds.

\item  However, there is a weaker statement that will be useful for us: if $S$ is a $\mathbb{Z}/p^n\mathbb{Z}$-scheme and $f\colon X \to S$ is a smooth proper scheme with geometrically connected fibers such that $R^1f_*\mu_{p^m}$ is representable by an $S$-flat group algebraic space, then the fppf sheaf $R^2f_*\mu_{p^m}$ is representable by an $S$-algebraic space of finite presentation with affine geometric fibers. This follows from recent work of Madapusi-Mondal (see \cite[Thm. 8.2.1(ii)]{madapusi2025perfectfgaugesfiniteflat}) and, when $S$ is an $\mathbb{F}_p$-scheme, from that of Bragg-Olsson (see, for example, \cite[Cor. 1.6, Cor. 1.11]{bragg2025representabilitycohomologyfiniteflat} for the case when $m=1$). Indeed, their hypotheses are satisfied as $f_*\mu_{p^m}=\mu_{p^m}$ and $R^1f_*\mu_{p^m}=\mathrm{Pic}_{X/S}[p^m]$, which are both representable by finite locally free group schemes over $S$.
\end{enumerate}
\end{remark}

\begin{lemma} \label{lem:R2inj} Let $(A,\mathfrak{m})$ be a complete local Noetherian ring and suppose its residue field is separably closed of positive characteristic $p$. If $m \geq 1$ and $\pi\colon Z \to S=\Spec A$ is a proper and flat map with the property that $R^i\pi_*\mu_{p^m} \to S$ is representable by a finite locally free group scheme for $i<2$, then the natural map of abelian groups
\[R^2\pi_*\mu_{p^m}(\Spec A) \to \invlim_n R^2\pi_*\mu_{p^m}(\Spec A/p^n)\]
is injective. \end{lemma}

\begin{proof} Since $(p) \subset \mathfrak{m}$, $A$ is $p$-complete. We denote by $S_n=\Spec A/p^{n+1}$, and $\pi_n\colon Z_n=Z \times_S S_n \to S_n$. Next, consider the Leray spectral sequence associated to $\pi$ and $\mu_{p^m}$ and note that by \cite[Prop. 3.1]{zbMATH06126985}, the fact that $S$ is strictly Henselian implies
\[E_2^{2,1}=H^2(S,R^1\pi_*\mu_{p^m})=0=H^3(S,\pi_*\mu_{p^m})=E^{3,0}_2.\]
As such, $E^{0,2}_{\infty}=H^0(S,R^2\pi_*\mu_{p^m})$ and we argue similarly to deduce that $E^{1,1}_{\infty}=H^1(S,R^1\pi_*\mu_{p^m})$ and $E^{2,0}_{\infty}=H^2(S,\pi_*\mu_{p^m})=0$. Note that this argument is also valid for $\pi_n$ and $\mu_{p^m}$ over each $S_n$ since they are the spectra of rings which are complete with respect to (the images of) $\mathfrak{m}$. Putting this together we obtain short exact sequences expressing $H^2(Z,\mu_{p^m})$ as well as the $H^2(Z_n,\mu_{p^m})$ in terms of other cohomology groups. Taking into consideration the restriction maps between these and taking limits, we obtain the following commutative diagram with exact rows:
\[
\begin{tikzcd}
  0 \arrow[r] & H^1(S,R^1\pi_*\mu_{p^m})  \arrow[d] \arrow[r] & H^2(Z,\mu_{p^m}) \arrow[d,"r"] \arrow[r] & H^0(S,R^2\pi_*\mu_{p^m}) \arrow[d] \arrow[r] & 0  \\
  0 \arrow[r] & \invlim H^1(S_n,R^1(\pi_n)_*(\mu_{p^m})) \arrow[r] & \invlim H^2(Z_n,\mu_{p^m}) \arrow[r] & \invlim H^0(S_n,R^2(\pi_n)_*\mu_{p^m})  
\end{tikzcd}
\]
We have to show that the rightmost vertical arrow is injective. For this it suffices to show the middle vertical arrow is injective and that the leftmost vertical arrow is surjective. The latter follows from, for example, \cite[Ex. 5.6.7]{cesnavicius2023purity} and the fact that $R^1\pi_*\mu_{p^m}$ is representable by a finite locally free commutative group scheme over $S$. To show that the middle vertical arrow is injective, first note that the theory of continuous flat cohomology (see (\ref{eqn:Milnor})) furnishes an exact sequence
\[0 \to {\invlim}^1 H^1(Z_n,\mu_{p^m}) \to H^2(\mathfrak{Z},\mu_{p^m}) \to \invlim H^2(Z_n,\mu_{p^m}) \to 0,\]
where $\mathfrak{Z}$ is the $p$-adic formal scheme associated to $Z$ and that $r$ factors through the natural map $r'\colon H^2(Z,\mu_{p^m}) \to H^2(\mathfrak{Z},\mu_{p^m})$. Moreover, $r'$ is injective (see Theorem \ref{thm:formalinj}). Thus, to finish the proof it suffices to show 
\[{\invlim}^1 H^1(Z_n,\mu_{p^m})=0.\]
Therefore it suffices to show the inverse system $(H^1(Z_n,\mu_{p^m}))$ is Mittag-Leffler. Since $S_n$ is strictly Henselian, we have $H^2(S_n,\pi_*\mu_{p^m})=0$ and therefore there are exact sequences
\[0 \to H^1(S_n,\pi_*\mu_{p^m}) \to H^1(Z_n,\mu_{p^m}) \to H^0(S_n,R^1\pi_*\mu_{p^m}) \to 0.\]
The sequence $(H^1(S_n,\pi_*\mu_{p^m}))_n$ consists of surjective maps (see, e.g. \cite[Cor. 5.2.10]{cesnavicius2023purity}) so is Mittag-Leffler. To see the same for $(H^0(S_n,R^1\pi_*\mu_{p^m}))$ use Elkik approximation (see \cite[Cor. 1 p. 567]{elkik}). Indeed, the aforementioned result applied to $R^1\pi_*\mu_{p^m}/\Spec A$ with $I=(p)$ and $T=\Spec A$ implies for a fixed $j \geq 0$ there is an $n \geq j$ so that, if an element $\epsilon_j \in H^0(S_j,R^1\pi_*\mu_{p^m})$ extends to $H^0(S_n,R^1\pi_*\mu_{p^m})$ then there is an $\epsilon \in H^0(S,R^1\pi_*\mu_{p^m})$ extending $\epsilon_j$. This implies that $(H^0(S_n,R^1\pi_*\mu_{p^m}))$ is Mittag-Leffler, and therefore $(H^1(Z_n,\mu_{p^m}))$ is as well, as desired.
 \end{proof}

\begin{lemma} \label{lem:rigidity} Let $S$ be a scheme and suppose $h\colon X \to S$ is a proper flat morphism of algebraic spaces of finite presentation such that the natural map $\mathcal{O}_S \to h_*\mathcal{O}_X$ is an isomorphism and remains so after arbitrary base change along $S$.

\begin{enumerate} \item If $Y$ is an $S$-finitely presented algebraic space with affine fibers, then any $S$-morphism $X \to Y$ factors through the structure map $h\colon X \to S$. 

\item If $\pi\colon Z \to S$ is a proper smooth scheme with geometrically integral fibers with the property that $R^1\pi_*\mu_n \to S$ is representable by a finite locally free $S$-group scheme for every $n$, then any morphism of sheaves $f\colon X \to R^2\pi_*\mu_n$ is constant. That is, $f$ factors through the structure map 
\[X \xrightarrow{h} S \xrightarrow{\tilde{f}} R^2\pi_*\mu_n.\]
\end{enumerate} \end{lemma}

\begin{proof} We begin by showing (1). Since these statements are local on $S$, we may assume $S$ is affine. By standard approximation methods, we may assume $S$ is finite-type over $\mathbb{Z}$. To show the statement in (1) it is enough to show the map of sheaves on the big fppf site of $S$ 
\[j\colon Y \to \underline{\mathrm{Hom}}_S(X,Y) \quad \quad (T \xrightarrow{t} Y) \mapsto (X_T \xrightarrow{h_T} T \xrightarrow{t} Y)\] 
is an isomorphism. Indeed, the statement in (1) is equivalent to $j(S)$ being a bijection. By fppf descent, we may pass to $X \to S$ to check that $j$ is an isomorphism. In particular, we may replace $S$ with $X$ and assume that $X/S$ has a section $\sigma$. Let $h\colon X \to S$ denote the structure map, note that $j(S)$ being a bijection is equivalent to the statement that any $S$-map $f\colon X \to Y$ is equal to $g=f \circ \sigma \circ h$. By \cite[Thm. 1.2]{MR4009673}, the sheaf of $S$-maps from $X$ to $Y$, $H$, is representable by an algebraic space locally of finite presentation. Thus, the inclusion of the equalizer $i\colon E(f,g) \to S$ is a representable monomorphism by \cite[Tag 0B89]{stacks-project}. Observe that $i$ is a bijection on $A$-points for all local Artin rings $A$: we have $\mathrm{Hom}_A(X_A,Y_A)=\mathrm{Hom}_A(\Spec A, Y_A)$ since $Y_A$ is affine (since its reduction is, see \cite[Thm. 8.1]{RydhApproximation}) and $(h_{A})_*\mathcal{O}_{X_A} \cong \mathcal{O}_A$. Thus, $i$ is smooth by \cite[Tag 02HX (3)]{stacks-project} and therefore an isomorphism by \cite[Tag 025G]{stacks-project}. This proves (1).

To show (2), we will show that any $S$-map $f\colon X \to R^2\pi_*\mu_n$ is equal to $g=f \circ \sigma \circ h$ where $\sigma \in X(S)$ for some fixed $n \geq 2$. As above, we assume that $S$ is finite-type over $\mathbb{Z}$ and that $h \colon X \to S$ has a section $\sigma$.  Moreover, since $R^2\pi_*\mu_{ab} \cong R^2\pi_*\mu_a \times R^2\pi_*\mu_b$ (for $a,b$ relatively prime integers) we may assume that $n$ is a power of a prime $p$. If $f$ and $g$ are distinct maps, then there is a closed point $q \in X$ such that the restrictions of $f$ and $g$, along the completion of the strictly local ring $\Spec \hat{\mathcal{O}}_{X,q}^{\mathrm{sh}} \to X$, are distinct. Indeed, $R^2\pi_*\mu_{p^m}$ is a limit preserving fppf sheaf so the restriction maps 
\[R^2\pi_*\mu_{p^m}(X) \to \prod_{q \in |X|} R^2\pi_*\mu_{p^m}(\mathcal{O}_{X,q}^{\mathrm{sh}}) \to \prod_{q \in |X|} R^2\pi_*\mu_{p^m}(\hat{\mathcal{O}}_{X,q}^{\mathrm{sh}})\]
are injective (since $\hat{\mathcal{O}}_{X,q}^{\mathrm{sh}}$ is a filtered colimit of smooth $\mathcal{O}_{X,q}^{\mathrm{sh}}$-algebras, by Popescu, e.g., \cite[Tags 07GC, 07QR]{stacks-project} which we may apply as $X$ is excellent). Now, if the residue characteristic of this local ring is distinct from $p$, then we apply (1) and Remark \ref{rem:similartoHoobler} (1) to deduce that the restrictions of $f$ and $g$ agree near $q$ since they agree over $S \times \mathbb{Z}[1/p]$. As such we assume that $p$ is also the residue characteristic of $\hat{\mathcal{O}}_{X,q}^{\mathrm{sh}}$. Now note that if we restrict the maps $f,g$ to the fiber over $\mathbb{Z}/p^r$, they must agree. Indeed, by (1) and Remark \ref{rem:similartoHoobler} (2) all maps $X \times_{\Spec \mathbb{Z}} \Spec \mathbb{Z}/p^r \to R^2\pi_*\mu_{p^m}|_{\Spec \mathbb{Z}/p^r}$ are constant. Thus, to show the result it suffices to show that the map 
\[R^2\pi_*\mu_{p^m}(\Spec \hat{\mathcal{O}}_{X,q}^{\mathrm{sh}}) \to \invlim R^2\pi_*\mu_{p^m}(\Spec \hat{\mathcal{O}}_{X,q}^{\mathrm{sh}}/p^r)\]
is injective. This holds by Lemma \ref{lem:R2inj} since the hypothesis forces $Z/S$ to be cohomologically flat in dimension zero and therefore $\pi_*\mu_n=\mu_n$.  \end{proof}

\begin{proposition} \label{prop:pcube} Fix a scheme $S$ and let $\mathrm{AbSch}/S$ be the category of abelian schemes. Then for $n \geq 1$ the functor $H^2(-,\mu_{n})\colon (\mathrm{AbSch}/S)^{\mathrm{op}} \to \mathrm{Ab}$ is quadratic. That is, if $p_i\colon A_i \to S$ are abelian $S$-schemes for $1 \leq i \leq 3$ then the map
\[\prod_{(i,j) \in J} H^2(s_{ij},\mu_{n})\colon H^2(\prod_{i=1}^3 A_i,\mu_{n}) \to \prod_J H^2(A_i \times_S A_j,\mu_{n})\]
is injective where $s_{ij}\colon A_i \times_S A_j \hookrightarrow \Pi_{i=1}^3 A_i$ are the natural inclusions. \end{proposition}

\begin{proof} We denote $p_3=\pi$. Let $y \in H^2(\prod_{i=1}^3 A_i,\mu_{n})$ lie in the kernel of the map. Consider the commutative diagram associated to the pullback of the projection $\mathrm{pr}_{12}\colon \Pi_{i=1}^3 A_i \to A_1 \times A_2$ along the inclusion $A_2 \xrightarrow{(e,\mathrm{id})} A_1 \times_S A_2$: 
\[
\begin{tikzcd}[column sep=large, row sep=large]
    H^2\!\left(\prod_{i=1}^3 A_i,\mu_n\right)
        \arrow[r]
        \arrow[d, "s_{23}^*"]
    &
    H^0\!\left(A_1 \times_S A_2,
        R^2(\mathrm{pr}_{12})_*\mu_n\right)
        \arrow[d]
    \\
    H^2\!\left(A_2 \times_S A_3,\mu_n\right)
        \arrow[r]
    &
    H^0\!\left(A_2,
        R^2(\mathrm{pr}_{12})_*\mu_n\right)
\end{tikzcd}
\]
Since $\mathrm{pr}_{12}$ is the pullback of $\pi$, the rigidity Lemma \ref{lem:rigidity} (2) implies
\[H^0(A_1 \times_S A_2, R^2(\mathrm{pr}_{12})_*\mu_{n}) \xrightarrow{\sim} H^0(S,R^2\pi_*\mu_{n}) \xleftarrow{\sim} H^0(A_2,R^2(\mathrm{pr}_{12})_*\mu_{n}) \]
Therefore the right-hand vertical arrow is an isomorphism and since $y|_{A_2 \times_S A_3}=s_{23}^*(y)=0$, this implies $y \in K= \mathrm{Ker}[H^2(\Pi_{i=1}^3 A_i,\mu_{n}) \to H^0(A_1 \times_S A_2,R^2(\mathrm{pr}_{12})_*\mu_{n})]$. By the Leray spectral sequence associated to $\mu_{n}$ and the morphism $\mathrm{pr}_{12}\colon \Pi_{i=1}^3 A_i \to A_1 \times_S A_2$ we have a functorial split exact sequence
\[0 \to H^2(A_1 \times_S A_2,\mu_{n}) \to K \to H^1(A_1 \times_S A_2,R^1(\mathrm{pr}_{12})_*\mu_{n}) \to 0\]
Indeed, split exactness follows from the existence of a section $A_1 \times_S A_2 \xrightarrow{(\mathrm{id},\mathrm{id},e)} \Pi_{i=1}^3 A_i$ of $\mathrm{pr}_{12}$. Since $y$ restricted to this section vanishes by hypothesis, we are reduced to the case when $y \in H^1(A_1 \times_S A_2,R^1(\mathrm{pr}_{12})_*\mu_{n})$. Moreover, by the functoriality of the Leray spectral sequence, and the fact that $y|_{S \times S \times A_3}=0$, it follows that $y \in H_N^1(A_1 \times_S A_2,R^1(\mathrm{pr}_{12})_*\mu_{n})$.

Note that $R^1(\mathrm{pr}_{12})_*\mu_{n}$ is the restriction of the sheaf $H=R^1\pi_*\mu_{n}$ along $A_1 \times_S A_2 \to S$. Now, by Lemma \ref{rem:dualityptorsion} (2) applied to $p_1 \times p_2 \colon A_1 \times_S A_2 \to S$ and $H/S$, restricting via $(e,\mathrm{id}_{A_2})$ and $(\mathrm{id}_{A_1},e)$ yields an isomorphism:
\[H_N^1(A_1 \times_S A_2,H) \cong H_N^1(A_1,H) \times H^1_N(A_2,H)\]
However, the image of $y$ in these groups is trivial by functoriality of the Leray spectral sequence once again (since $y|_{S \times A_2 \times A_3}$ and $y|_{A_1 \times S \times A_3}$ both vanish). Therefore $y=0$, as desired. \end{proof}

\begin{remark} \label{rem:mmotherarg} Proposition \ref{prop:pcube} may not require Lemma \ref{lem:rigidity} (2). Indeed, one may replace its use above with Lemma \ref{lem:rigidity} (1) if one can show that $R^2\pi_*\mu_{n}/S$ is representable by an algebraic space of finite presentation (because then this algebraic space necessarily has affine geometric fibers). This is claimed in \cite[Cor. 8.2.3]{madapusi2025perfectfgaugesfiniteflat}. Here we have opted to show how \emph{formal} representability is enough when used in tandem with classical approximation results. \end{remark}

The result in Proposition \ref{prop:pcube} allows us to omit the hypothesis $\ell \in \mathcal{O}_S^{\times}$ in Hoobler's Theorem \ref{thm:Hoobler} and its Corollary \ref{cor:hooblercor}. In fact, with a little more work one may remove the torsion hypothesis as well. 
\begin{corollary} \label{cor:alln} Let $S$ be a scheme. Then the functor $H^2(-,\mathbb{G}_m)\colon (\mathrm{AbSch}/S)^{\mathrm{op}} \to \mathrm{Ab}$ is quadratic. \end{corollary}

\begin{proof} By the Leray spectral sequence the functor $A/S \mapsto H^2(A,\mathbb{G}_m)$ is filtered by sub or quotient functors of $A/S \mapsto H^2(S,\mathbb{G}_m)$, $H^1(S,\mathrm{Pic}_{A/S})$, and $H^0(S,R^2(A/S)_*\mathbb{G}_m)$ (where we are using the \'etale higher direct images). By Example \ref{ex:quadratic} (1), it suffices to show that each of these functors are quadratic. Note that the constant functor $H^2(S,\mathbb{G}_m)$ is quadratic, so it remains to show that the other two functors are quadratic. 

Observe that the functor $A/S \mapsto H^0(S,\mathrm{Pic}_{A/S})=\mathrm{Pic}(A)/\mathrm{Pic}(S)$ is quadratic (since it is the quotient of a quadratic functor by Example \ref{ex:quadratic} (2)). Using Remark \ref{rem:splitquad} we see that for any triple of abelian $S$-schemes $X_1,X_2,X_3$ there is a natural isomorphism of sheaves
\[\mathrm{Pic}_{X_1 \times_S X_2 \times_S X_3/S} \to \prod_{i=1}^3 \mathrm{Pic}_{X_i/S} \times_S \prod_{i<j} \mathrm{Ker}[f_{ij}\colon \mathrm{Pic}_{X_i \times_S X_j/S} \to \mathrm{Pic}_{X_i/S} \times_S \mathrm{Pic}_{X_j/S}].\]
Moreover, for each pair $1 \leq i <j \leq 3$, the kernels of $f_{ij}$ above are a direct summand of $\mathrm{Pic}_{X_i\times_S X_j/S}$ and therefore applying $H^1(S,-)$ to both sides yields an isomorphism
\[H^1(S,\mathrm{Pic}_{X_1 \times_S X_2 \times_S X_3/S}) \to \prod_{i=1}^3 H^1(S,\mathrm{Pic}_{X_i/S}) \oplus \bigoplus_{i<j} \mathrm{Ker}[H^1(S,f_{ij})].\]
Applying Remark \ref{rem:splitquad} now shows that the functor $A/S \mapsto H^1(S,\mathrm{Pic}_{A/S})$ is quadratic. 

It remains to show that $A/S \mapsto H^0(S,R^2(A/S)_*\mathbb{G}_m)$ is quadratic. This is a local question, so we may assume that $S$ is an affine scheme. Since higher direct images are limit-preserving, we may assume that $S$ is finite-type over $\mathbb{Z}$. In fact, we may even assume that $S$ is the spectrum of a complete local ring with separably closed residue field. Indeed, for any abelian scheme $\pi\colon A \to S$ the following restriction maps are injective
\[H^0(S,R^2\pi_*\mathbb{G}_m) \to \prod_{q \in |S|} H^0(\Spec \mathcal{O}_{S,q}^{\mathrm{sh}},R^2\pi_*\mathbb{G}_m) \to \prod_{q \in |S|} H^0(\Spec \hat{\mathcal{O}}_{S,q}^{\mathrm{sh}},R^2\pi_*\mathbb{G}_m).\]
Indeed, this follows because $\hat{\mathcal{O}}_{S,q}^{\mathrm{sh}}$ is a filtered colimit of smooth $\mathcal{O}_{S,q}^{\mathrm{sh}}$-algebras, by Popescu, e.g., \cite[Tags 07GC, 07QR]{stacks-project} (which we may apply as $S$ is excellent). Therefore we may and do assume that $S=\Spec R$ where $(R,\mathfrak{m},k)$ is a complete local ring with separably closed residue field. We will conclude the proof by showing that the functor 
\[A/\Spec R \mapsto H^2(A,\mathbb{G}_m)=H^0(\Spec R,R^2(A/\Spec R)_*\mathbb{G}_m)\] 
is quadratic. 

For any abelian scheme $A \to S=\Spec R$ the restriction map $H^2(A,\mathbb{G}_m) \to H^2(\hat{A},\mathbb{G}_m)$ is injective by Theorem \ref{thm:formalinj} (here $\hat{A}$ denotes the formal completion of $A$ along the closed fiber of $A/S$). Therefore, it suffices to show the functor $A/S \mapsto H^2(\hat{A},\mathbb{G}_m)$ is quadratic. The Milnor sequence as in (\ref{eqn:Milnor}) and Example \ref{ex:quadratic} (1) then shows it suffices to establish that the functors $A/S \mapsto {\invlim}_i^1\mathrm{Pic}(A \times_S \Spec R/\mathfrak{m}^{i+1})$ and $A/S \mapsto \invlim_i H^2(A \times_S \Spec R/\mathfrak{m}^{i+1},\mathbb{G}_m)$ are each quadratic. Recall that if $\{C_i\}_{i \geq 0}$ is an inverse system of abelian groups, the kernel (resp. cokernel) of the map
\[\prod_{i=0}^{\infty} C_i \to \prod_{i=0}^{\infty} C_i \quad \quad (c_i) \mapsto ((c_{i+1})|_{C_i} - c_i)\]
calculates $\invlim C_n$ (resp. ${\invlim}^1 C_n$). Therefore, since the product of quadratic functors is quadratic, it suffices to show $A/S \mapsto H^2(A \times_S \Spec R/\mathfrak{m}^{i+1},\mathbb{G}_m)$ and $A/S \mapsto 
\mathrm{Pic}(A \times_S \Spec R/\mathfrak{m}^{i+1})$ are quadratic. The latter follows from Example \ref{ex:quadratic} (2), and we conclude by explaining the former via induction. The base case (when $i=0$) follows directly by combining Proposition \ref{prop:pcube} with Example \ref{ex:quadex} (1). Indeed, in this case the whole $H^2$ is torsion. For the inductive step, use the fact that $A/S \mapsto H^2(A_0,\mathcal{O}_{A_0})=\bigwedge^2 H^1(A_0,\mathcal{O}_{A_0})$ is a quadratic functor and the functorial exact sequence for each $i \geq 0$
\[H^2(A_0,\mathcal{O}_{A_0}) \otimes_k \mathfrak{m}^{i+1}/\mathfrak{m}^{i+2} \to H^2(A_{i+1},\mathbb{G}_m) \to H^2(A_{i},\mathbb{G}_m).\]
 The result now follows.\end{proof}

This result imposes additional structure on the functors (see, e.g., \cite[p. 58-59]{MR282985}) which allows one to describe the action of the multiplication by $[n]$ maps on the groups $H^2_N(A,\mathbb{G}_m)$. In this way, we obtain the following.

\begin{corollary} \label{cor:pkills} Let $S$ be a scheme and $A/S$ an abelian scheme. If $y \in H^2_N(A,\mathbb{G}_m)$ (or if $y \in H^2_N(A,\mu_d)$ for any integer $d \geq 1$), then for every integer $n$
\[[n]^*y=n^2y+(\frac{n^2-n}{2})([-1]^*(y)-y)=\frac{n^2+n}{2}y+\frac{n^2-n}{2}[-1]^*(y)\]
In particular, if $y \in H^2_N(A,\mathbb{G}_m)$ is $m$-torsion for any integer $m \geq 1$, then $[2m]^*y=0$ and therefore $y \in \mathrm{Br}(A)$ if $S$ is quasi-compact. \end{corollary}

\section{Divisibility of Abelian torsors and quotient stacks} 

Fix an abelian scheme $A/S$, an $A$-torsor $T/S$, and a positive integer $n$. $T$ is said to be $n$-\emph{divisible} if the corresponding class $[T] \in H^1(S,A)$ is so. This is equivalent to the existence of another $A/S$-torsor $T'/S$ and an $S$-morphism $T' \to T$ which is equivariant for the group homomorphism $[n]\colon A \to A$. Indeed, the long exact sequence associated to the Kummer sequence $0 \to A[n] \to A \xrightarrow{[n]} A \to 0$ yields
\begin{equation}\label{eq:Kummer}\cdots \to H^1(S,A) \xrightarrow{[n]} H^1(S,A) \xrightarrow{\phi} H^2(S,A[n]) \to \cdots.\end{equation}
In general, torsors $T$ need not be $n$-divisible (equivalently, $\phi$ in (\ref{eq:Kummer}) need not be zero).

\begin{Example} Let $S$ denote an Enriques surface over $\mathbb{C}$ and let $A/\mathbb{C}$ denote an abelian variety of dimension $g \geq 1$. The Kummer sequence induces an exact sequence 
\[A(S) \xrightarrow{\times 2} A(S) \to H^1(S,A[2]) \xrightarrow{f} H^1(S,A) \xrightarrow{\times 2} H^1(S,A).\] 
In fact, the map $f$ is an isomorphism. Indeed, all maps $S \to A$ are constant (since $A$ has non-zero $1$-forms but $S$ does not), so the restriction map $A(\mathbb{C}) \to A(S)$ is a bijection and therefore $\times 2:A(S) \to A(S)$ is surjective. Also, every $A$-torsor splits over the K3 cover $X \to S$: since $X$ is regular $H^1(X,A)$ is torsion (see \ref{rem:torsortorsionregular}), but also $\pi_1(X)=0$ so $H^1(X,A)=0$. It follows that every $A$-torsor on $S$ is $2$-torsion by a trace argument and therefore $f$ is an isomorphism, as desired. However, $H^1(S,A[2])=H^1(S,(\mathbb{Z}/2)^{2g})=(\mathbb{Z}/2)^{2g}$, which is not a $2$-divisible group. \end{Example}

Thus, the map $\phi$ in long exact sequence (\ref{eq:Kummer}) gives rise to a non-zero degree two cohomology class for every $A$-torsor $T$ which is not $n$-divisible. However, if the gerbe corresponding to $\phi([T])$ has favorable geometric properties, then the torsor $T/S$ will be $n$-divisible after passing to a finite locally free cover of $S$. 

\begin{proposition} \label{prop:quotientstackcover} Suppose $S$ is a scheme with an ample line bundle. Let $A/S$, $T/S$, $n$, and $\phi$ be as above. If the gerbe corresponding to $\phi([T])$ is a global quotient stack, then there is a finite locally free cover $S' \to S$ so that $T|_{S'}$ is $n$-divisible.\end{proposition}

\begin{proof}  By standard approximation methods (see, for instance, \cite[01ZA 01ZR]{stacks-project}), we may assume that $S$ is of finite-type over $\mathbb{Z}$. The class $\phi([T])=[\cX]$ is the $A[n]$-gerbe of liftings of $[T]$ under the multiplication by $n$-map. In other words, the groupoid $\mathcal{X}(B)$ consists of pairs $(J \to B, \psi\colon J \to T|_B)$ where $J$ is an $A|_B$-torsor and $J \to T|_{B}$ is equivariant for the map $[n]\colon A|_B \to A|_B$. Since $\cX$ is a global quotient stack and a gerbe over a scheme with ample line bundle, it admits a finite locally free cover by a scheme $Z \to \cX$ using \cite[Cor. 4.5]{oneres} (or \cite[Thm. 1]{KreschVistoli} when $S$ is defined over a field and $n$ is prime to the characteristic). 

Note that the composition $Z \to \cX \to S$ is proper, flat, and quasi-finite since $\cX \to S$ is. Indeed, a gerbe banded by the finite flat group scheme $A[n]$ over $S$ is proper, smooth and quasi-finite. Since $Z$ is a scheme, this implies $Z \to S$ is a finite locally free morphism. Moreover, after base changing along $Z \to S$, the gerbe of liftings $\cX$ admits a section. Thus, we see that $T|_Z$ is $n$-divisible, as desired. \end{proof}

As such, the geometry of abelian torsors is intimately related to the global structure of certain algebraic stacks over $S$. Next, we show that gerbes banded by finite locally free commutative group schemes often have a desirable global structure.

\begin{Theorem} \label{thm:finiteflatquotientstacks} Let $S$ denote a scheme with an ample line bundle and suppose that $G/S$ is a finite locally free commutative group scheme. If $X/S$ is a gerbe banded by $G$, then $X$ is a global quotient stack and has the resolution property. \end{Theorem}

\begin{proof} By standard approximation techniques, we assume that $S$ is finite-type over $\mathbb{Z}$. Let $T=G^{\vee}$ denote the Cartier dual of $G$, then the structure map $T \to S$ is finite locally free. Consider $X_T$ and observe that by the definition of the Cartier dual, there is a universal character $u\colon G_T \to \mathbb{G}_{m,T}$. Therefore, passing to cohomology we obtain a map $H^2(T,G_T) \to H^2(T,\mathbb{G}_{m,T})$ which sends $[X_T] \mapsto [Y]$ where $Y$ is a $\mathbb{G}_{m,T}$-gerbe over $T$. Note that there is a map of gerbes $g\colon X_T \to Y$ which induces $u$ on the associated map on bands. Moreover, since $G_T$ is killed by its order, so is $X_T$ and therefore the gerbe $Y$ must also be torsion. Thus, by Gabber's result (see \cite{gabber1981some}, \cite[Thm. 4.2.1]{MR4304038}) the class $[Y]$ is represented by an Azumaya algebra, and so by Theorem \ref{thm:EHKVquotient} there is a twisted vector bundle $V$ on $Y$ of constant positive rank. Consider the resulting vector bundle $W=(X_T \to X)_*g^*V$ on $X$. It remains to check that $W$ is faithful. We check this \'etale-locally on $S$ so we may assume $X$ is neutral (and therefore so is $X_T$ and $Y$). Since $V$ is a twisted sheaf, it corresponds to a power of the tautological representation on $\mathbb{G}_{m,T}$ (indeed, $T$ may be taken to be semi-local here, so supports no non-trivial vector bundles of constant rank). Thus the faithfulness of $W$ follows from Example \ref{ex:dualunivtrick}. That $X$ satisfies the resolution property follows from \cite[Thm 2.6]{olander2025gerbestrigonalizablegroupschemes}. \end{proof}

\begin{proposition} \label{lem:divisibleafterflat} Let $S$ denote a scheme with an ample line bundle, and let $A/S$ be an abelian scheme. Suppose $t\colon T \to S$ is an abelian torsor under the abelian scheme $A/S$, and let $n>0$ be an integer. Then given any $y \in H^2(T,\mathbb{G}_m)[n]$, there is a finite locally free cover $T' \to T$ such that $y|_{T'}=0$. In particular, $y$ lies in $\mathrm{Br}(T)$. \end{proposition}

\begin{proof} By standard approximation methods, we may assume that $S$ is of finite-type over $\mathbb{Z}$. First observe that we may assume $y \in H^2(T, \mu_n)$. By Proposition \ref{prop:quotientstackcover}, there is a finite locally free cover $S' \to S$ such that $T_{S'}$ is $2n$-divisible in $H^1(S',A_{S'})$. In other words, over $S'$ there is another $A_{S'}$ torsor $t'\colon T' \to S'$ equipped with a finite locally free map $g\colon T' \to T_{S'}$ which is equivariant for $[2n]\colon A_{S'} \to A_{S'}$. We claim that the image $y'$ of $y|_{T'}$ in $H^0(S',R^2t'_*\mu_n)$ is zero. Indeed, this can be checked fppf locally on $S'$, so we may assume that $S'$ is the spectrum of a strictly local ring. Thus, we may assume $T' \cong T \cong A$, $g=[2n]$, and $y|_{T_{S'}} \in H^2_N(A_{S'},\mu_n)$ (by, e.g., \cite[Prop. 3.1]{zbMATH06126985}). As such, $y'=0$ by Corollary \ref{cor:pkills}. Therefore, by replacing $T$ with $T'$, we may assume that $y \in \mathrm{Ker}[H^2(T,\mu_n) \to H^0(S,R^2t_*\mu_n)]$. 

Next, we look at the image $\bar{y}$ of $y$ in $H^1(S,R^1t_*\mu_n)$ via the Leray spectral sequence. Since $R^1t_*\mu_n=\mathrm{Pic}_{T/S}[n]$ is finite locally free, we may assume $\bar{y}=0$ by replacing $S$ with the total space of the corresponding $\mathrm{Pic}_{T/S}[n]$-torsor. Thus, $y \in \mathrm{Im}[H^2(S,\mu_n) \to H^2(T,\mu_n)]$. To conclude use that any $\mu_n$-gerbe $Y/S$ on a scheme with an ample line bundle is a quotient stack (see Example \ref{ex:quotientstacks}) and apply \cite[Cor 4.5]{oneres} to obtain a finite locally free cover $Z \to Y \to S$. Thus, after replacing $S$ with $Z$ we see that $y=0$, as desired. \end{proof}

We end with the following theorem.

\begin{Theorem} \label{lem:quotientstacks} Let $S$ denote a scheme with an ample line bundle, suppose $T/S$ is a smooth proper morphism of algebraic spaces with the property that every geometric fiber has the structure of an abelian variety. Then $\mathrm{Br}'(T)=\mathrm{Br}(T)$.
\end{Theorem}

\begin{proof}This follows from Proposition \ref{prop:fiberwise}, Theorem \ref{thm:finiteflatquotientstacks} and Proposition \ref{lem:divisibleafterflat}. \end{proof} 

\section{Appendix: Quadratic functors} \label{sec:quadratic}

Let $\mathcal{C}$ denote a pointed category. This means $\mathcal{C}$ admits an object which is both final and initial and we call it the zero object $0$. Suppose furthermore that $\mathcal{C}$ admits finite coproducts (denoted using $\vee$). Then for any finite set of objects $X_1,...,X_n$ in $\mathcal{C}$ and any subset $I=\{a_1,...,a_j\} \subset J= \{1,...,n\}$ there is the natural coproduct map $c^I_J\colon X_{a_1} \vee \dots \vee X_{a_j} \to X_1 \vee \dots \vee X_n$ and the canonical map $\sigma_I^J\colon X_1 \vee \dots \vee X_n \to X_{a_1} \vee \dots \vee X_{a_j}$ induced by $X_j \to 0 \to  X_{a_1} \vee \dots \vee X_{a_j}$ for $j \notin I$ and the natural coproduct map otherwise.

\begin{definition} \label{def:quadratic} Let $\mathcal{C}$ be a pointed category with finite coproducts, then a functor $F\colon \mathcal{C} \to \mathrm{Ab}$ valued in abelian groups is \emph{quadratic} if for every triple of objects $X_1,X_2,X_3 \in \mathcal{C}$, the map $\beta^F_{X_1,X_2,X_3}$ defined as
\[F(\sigma_{\{12\}}^{\{123\}}) \times F(\sigma_{\{23\}}^{\{123\}}) \times F(\sigma_{\{13\}}^{\{123\}})\colon F(X_1 \vee X_2 \vee X_3) \to F(X_1 \vee X_2) \times F(X_2 \vee X_3) \times F(X_1 \vee X_3)\]
is injective. \end{definition}

\begin{remark} \label{rem:splitquad} An important fact about $\beta^F_{X_1,X_2,X_3}$ is that for any $F$ as in Definition \ref{def:quadratic} with $F(0)=0$, there is a natural splitting (see \cite[Prop. 1.4]{MR2770438}):
\[F(X_1 \vee X_2 \vee X_3)=\bigoplus_{i \in J} F(X_i) \oplus \bigoplus_{i<j} \mathrm{Ker}[F(X_i \vee X_j) \to F(X_i) \times F(X_j)] \oplus \mathrm{Ker}(\beta^F_{X_1,X_2,X_3}).\]
\end{remark}
\begin{Example} \label{ex:quadratic} The following well-known examples yield a large class of quadratic functors.

\begin{enumerate} 

\item The class of quadratic functors is closed under subobjects, quotients, and extensions (see, e.g., \cite[Prop. 1.7]{MR2770438}).

\item If $S$ is a scheme and $(\mathrm{AbSch}/S)^{\mathrm{op}}$ denotes the opposite category of abelian schemes over $S$, then the functor $A/S \mapsto \mathrm{Pic}(A)$ is quadratic.

\item The functor $F\colon (\mathrm{AbSch}/S)^{\mathrm{op}} \to \mathrm{Ab}$ sending $A/S \mapsto H^1(A,\mathcal{O}_A)$ is quadratic, as is the functor $\bigwedge^2 F$ which sends $A/S \mapsto \bigwedge^2 H^1(A,\mathcal{O}_A)$. 

\end{enumerate}

\end{Example}

\noindent The following lemma yields an alternate characterization of this notion. 

\begin{lemma} \label{lem:quadinjsurj} Let $\mathcal{C}$ be a pointed category with finite coproducts endowed with a functor $F\colon \mathcal{C} \to \mathrm{Ab}$. Then for any three objects $X_1,X_2,X_3 \in \mathcal{C}$, the map $\beta^F_{X_1,X_2,X_3}$ is injective if and only if the map $\alpha^F_{X_1,X_2,X_3}$ defined as
\[F(c_{\{123\}}^{\{12\}}) + F(c_{\{123\}}^{\{23\}}) + F(c_{\{123\}}^{\{13\}})\colon F(X_1 \vee X_2) \times F(X_2 \vee X_3) \times F(X_1 \vee X_3) \to F(X_1 \vee X_2 \vee X_3) \]
is surjective. \end{lemma}

\begin{proof} Note that the maps $0 \to X \to 0$ induce functorial splittings $F(X) \cong \mathrm{Ker}[F(X) \to F(0)] \oplus F(0)$ for every object $X$. Thus, by replacing $F$ with $X \mapsto \mathrm{Ker}[F(X) \to F(0)]$ we may assume $F(0)=0$. Next, we observe that for every nonempty subset $I \subset J=\{1,2,3\}$ the maps $c_J^I$ induce inclusions into $F(X_1 \vee X_2 \vee X_3)$ which give the splitting described in Remark \ref{rem:splitquad}:
\[F(X_1 \vee X_2 \vee X_3)=\bigoplus_{i \in J} F(X_i) \oplus \bigoplus_{i<j} \mathrm{Ker}[F(X_i \vee X_j) \to F(X_i) \times F(X_j)] \oplus \mathrm{Ker}(\beta^F_{X_1,X_2,X_3})\]
Using this, one sees that $F(X_1 \vee X_2 \vee X_3)= \mathrm{Im}(\alpha^F_{X_1,X_2,X_3}) \oplus \mathrm{Ker}(\beta^F_{X_1,X_2,X_3})$ and the result follows. \end{proof}
\noindent From this, one immediately obtains:
\begin{corollary} \label{cor:surjquad} Let $\mathcal{C}$ denote a pointed category with finite coproducts and suppose $G\colon \mathcal{C} \to \mathrm{Ab}$ is a functor.
\begin{enumerate} \item Suppose there is a filtered system of functors $\{G_i\colon \mathcal{C} \to \mathrm{Ab}\}_{i \in I}$ such that $G=\mathrm{colim}_{i \in I} G_i$. If each $G_i$ is quadratic then $G$ is as well.
 \item If $F \colon \mathcal{C} \to \mathrm{Ab}$ is a functor with a natural transformation $G \to F$ such that for each object $X$ in $\mathcal{C}$ the map $G(X) \to F(X)$ is surjective, then if $G$ is quadratic so is $F$.
 \end{enumerate} \end{corollary} 

\begin{Example} \label{ex:quadex} We apply Corollary \ref{cor:surjquad} to the opposite category of abelian $S$-schemes. 

\begin{enumerate} 
\item The hypotheses of Corollary \ref{cor:surjquad} are satisfied if $F(A/S)=H^2(A,\mathbb{G}_m)_{\mathrm{tors}}$ and $G_i(A/S)=H^2(A,\mu_i)$. Indeed, if $G=\mathrm{colim}_{i \in \mathbb{N}}G_i$ (ordered by divisibility in $i$) then $G$ admits a surjective natural transformation onto $F$ because the Kummer sequence functorially yields exact sequences for any $T$ and any $n \geq 1$: $0 \to \mathrm{Pic}(T)/n \to H^2(T,\mu_n) \to H^2(T,\mathbb{G}_m)[n] \to 0$. 
Thus, if the functor $A/S \mapsto H^2(A,\mu_i)$ is quadratic for every $i \in \mathbb{N}$ then the functor $F$ is as well.
\item Similarly, the hypothesis is satisfied if $\ell$ is any prime and $F(A/S)=H^2(A,\mathbb{G}_m)(\ell)$ (i.e. the $\ell$-primary torsion in $H^2(A,\mathbb{G}_m)$) and $G_i=H^2(A,\mu_{\ell^i})$. Thus, if the functor $A \mapsto H^2(A,\mu_{\ell^i})$ is quadratic for every $i \in \mathbb{N}$ then $F$ is as well. \end{enumerate} \end{Example}

\bibliography{mybib}
\bibliographystyle{plain}

\end{document}